\documentclass[pdflatex,sn-mathphys]{sn-jnl}

\usepackage{graphicx}%
\usepackage{multirow}%
\usepackage{amsmath,amssymb,amsfonts}%
\usepackage{amsthm}%
\usepackage{mathrsfs}%
\usepackage[title]{appendix}%
\usepackage{xcolor}%
\usepackage{textcomp}%
\usepackage{manyfoot}%
\usepackage{booktabs}%
\usepackage{algorithm}%
\usepackage{algorithmicx}%
\usepackage{algpseudocode}%
\usepackage{listings}%

\theoremstyle{thmstyleone}%
\newtheorem{theorem}{Theorem}
\newtheorem{proposition}[theorem]{Proposition}%

\newtheorem{corollary}{Corollary}

\newtheorem{lemma}{Lemma}

\theoremstyle{thmstyletwo}%
\newtheorem{remark}{Remark}%

\theoremstyle{thmstylethree}%
\newtheorem{definition}{Definition}%

\begin{document}

\title{Stability of Laguerre-Hahn Forms under Rational Spectral Transformations and their Compositions}


\author*[1]{\fnm{Mohamed} \sur{Khalfallah}}\email{mohamed.khalfallah@fsm.rnu.tn}

\author[2]{\fnm{Zélia} \sur{da Rocha}}\email{mrdioh@fc.up.pt}

\affil[1]{\orgdiv{Department of Mathematics}, 
\orgname{Faculty of Sciences of Monastir, University of Monastir}, 
\orgaddress{
\city{Monastir}, 
\postcode{5019}, 
\country{Tunisia}}}

\affil[2]{\orgdiv{Department of Mathematics, Center of Mathematics of University of Porto (CMUP)}, 
\orgname{Faculty of Sciences of  University of Porto}, 
\orgaddress{
\street{Rua do Campo Alegre n. 687}, 
\city{Porto}, 
\postcode{4169-007}, 
\country{Portugal}}}


\abstract{
In this paper, we study the stability of Laguerre-Hahn forms under rational spectral transformations. We derive explicit formulas for the polynomial coefficients of the Riccati differential equation satisfied by the transformed Stieltjes function. Our approach is based on a matrix representation of rational spectral transformations, which provides a unified treatment of several transformations of forms and their successive compositions. As a consequence, we obtain explicit results for associated, co-recursive, perturbed, inverse, Christoffel, and Geronimus transformations, as well as for modifications involving Dirac masses and their derivatives. We also examine the preservation of the semiclassical character under suitable transformations. The proposed method is systematized in an algorithm implemented in  {\it Mathematica$^{\circledR}$} for the symbolic computation of the transformed Riccati coefficients. As applications, we use this algorithm to determine explicitly the Riccati equations associated with rational spectral transformations of classical Bessel form and Laguerre-Hahn form of class 0 analogous to Bessel Case~1.
}




\maketitle


\section{Introduction}

The theory of orthogonal polynomials plays an important role in several areas of mathematics, including approximation theory, special functions, spectral theory, and the analysis of differential and difference operators. A fundamental aspect of this theory concerns the characterization of orthogonal polynomial sequences through differential equations, structure relations, and the algebraic properties of their associated linear functionals. The classical families of orthogonal polynomials, namely Hermite, Laguerre, Bessel, and Jacobi, constitute the basic examples of this approach. Their characterization by second-order differential equations with polynomial coefficients goes back to the work of Bochner \cite{Bochner1929}. For general accounts of orthogonal polynomials and their structural properties, we refer to \cite{Chihara-1978,Maroni-1991}.\\

An important extension of the classical theory is provided by semiclassical orthogonal polynomials.
These are associated with regular forms $u$ satisfying a distributional differential equation of the type
\begin{equation}
\label{eq:feqclassical-u}
(\Phi u)'+\Psi u=0,
\end{equation}
where $\Phi$ and $\Psi$ are polynomials.
Equivalently, the corresponding formal Stieltjes function, given by

$$
S(u)(z)=-\sum_{n\geq 0}\frac{(u)_n}{z^{n+1}},\quad (u)_n=\langle u, x^n\rangle,
$$
satisfies a first-order linear differential equation with polynomial coefficients 
\begin{equation}
\label{SEeq:semiclassical-u}
A(z)S'(u)(z)=C(z)S(u)(z)+D(z),
\qquad A\not\equiv0.
\end{equation}
These characterizations
provide a natural framework for the study of orthogonal polynomial sequences beyond the classical families. In particular, the notion of class, introduced through the degrees of the polynomial coefficients in \eqref{eq:feqclassical-u} or in \eqref{SEeq:semiclassical-u}, allows semiclassical forms to be organized according to their structural complexity. The algebraic formalism developed by Maroni \cite{Maroni-1987,Maroni-1991} has played a central role in the systematic investigation of these forms.

A broader family is constituted by the Laguerre-Hahn forms, whose formal Stieltjes functions satisfy a first-order Riccati differential equation with polynomial coefficients.
More precisely, a regular form $u$ is said to be of Laguerre-Hahn type if its formal Stieltjes function $S(u)$ satisfies
\begin{equation}\label{Ric_Eq}
A(z)S'(u)(z)=B(z)S^2(u)(z)+C(z)S(u)(z)+D(z),
\qquad A\not\equiv0,
\end{equation}
where $A$, $B$, $C$, and $D$ are polynomials. This differential characterization is equivalent to the functional equation
\begin{equation}
(Au)'+\psi u+B(x^{-1}u^2)=0,
\qquad
\psi=-A'-C,
\end{equation}
where $u^2$ denotes the Cauchy product of $u$ with itself. The equivalence between these two formulations, together with the corresponding structure relations, constitutes one of the fundamental aspects of Laguerre-Hahn theory \cite{Dini-these-1988,Maroni-1991}.\\

The Laguerre-Hahn family contains semiclassical forms as a particular subclass. Indeed, when $B=0$, the preceding Riccati equation reduces to the linear differential equation \eqref{SEeq:semiclassical-u}. However, the distinction between semiclassical and strict Laguerre-Hahn forms cannot, in general, be made solely from the vanishing or nonvanishing of the quadratic coefficient in an arbitrary Riccati representation.
The characterization of the semiclassical case therefore requires consideration of the possible simplifications of the corresponding equation
 \cite{Maroni-1991}.

From the perspective of the theory of orthogonal polynomials, the Laguerre–Hahn class is closely connected with differential equations and structure relations. In particular, strict Laguerre–Hahn orthogonal polynomials satisfy fourth-order linear differential equations with polynomial coefficients, whereas the semiclassical and classical cases admit further reductions. Several approaches to the construction of these equations have been developed, based on structure relations and algebraic elimination techniques \cite{Dini-these-1988,Dzoumba-these-1985}.
More recently, Khalfallah, Maroni, and da Rocha \cite{Article1} developed a constructive method for deriving four structure relations and a fourth-order differential equation satisfied by Laguerre–Hahn orthogonal polynomials. Their method was implemented in {\it Mathematica$^{\circledR}$} and illustrated through explicit examples involving Laguerre–Hahn forms of class zero analogous to Hermite, as well as a semiclassical family of class one. Corresponding results for Laguerre–Hahn polynomials of class zero analogous to Bessel were subsequently presented in \cite{Article2}.
Furthermore, a constructive method, together with an algorithm for deriving higher-order differential equations and structure relations for Laguerre–Hahn polynomials, was presented in \cite{Article4}. The results obtained therein concern the class-zero Laguerre–Hahn families analogous to Hermite.\\

Another important direction in the theory of orthogonal polynomials concerns the transformation of regular forms and the corresponding modifications of their orthogonal polynomial sequences. Such transformations arise naturally in the
study of recurrence coefficients, spectral perturbations, Jacobi matrices, and Darboux transformations \cite{Bueno,Chihara-1978,SpiridonovVinetZhedanov1997,Yoon}.
Among the most familiar examples are the Christoffel and Geronimus transformations, which correspond to the multiplication or division of a form by a polynomial.
Other transformations include associated, co-recursive, perturbed, and inverse forms, as well as modifications obtained by adding Dirac masses or their derivatives \cite{Alaya+M,Chihara1,Marcellan,Maroni-1990,Maroni-1991,Maroni-1996,Zhedanov}.
These operations provide a constructive way to generate new orthogonal polynomial sequences from previously known families.\\

A convenient framework for studying these operations is given by rational spectral transformations of formal Stieltjes functions. Let $u$ and $v$ be two regular forms. Their Stieltjes functions are related by a rational spectral transformation if
\begin{equation}
S(v)(z)=\frac{a(z)S(u)(z)+b(z)}{c(z)S(u)(z)+d(z)},
\end{equation}
where $a$, $b$, $c$, and $d$ are polynomials satisfying
\[
a(z)d(z)-b(z)c(z)\not\equiv0.
\]
When $c=0$, the transformation is linear, whereas the general case includes nonlinear fractional transformations of the Stieltjes function. The coefficients of the transformation can be collected into the polynomial matrix
\[
M(z)= 
\begin{pmatrix}
a(z)&b(z)\\
c(z)&d(z)
\end{pmatrix}.
\]
This matrix representation is particularly useful for describing successive transformations, since their composition is represented by matrix multiplication.\\

The study of rational spectral transformations was developed in particular by Zhedanov \cite{Zhedanov}, who showed that general rational spectral transformations can be expressed as finite compositions of four elementary transformations: Christoffel, Geronimus, associated, and anti-associated transformations. This decomposition provides a useful description of the algebraic
structure of rational spectral transformations.
It also establishes a connection between these transformations and the Laguerre-Hahn class, whose stability under rational spectral transformations was investigated in that work. Related connections with Darboux transformations,
self-similar reductions, and orthogonal polynomials were studied by Spiridonov,
Vinet, and Zhedanov \cite{SpiridonovVinetZhedanov1997}.
These developments highlight the role of rational spectral transformations in the
construction and analysis of orthogonal polynomial families.

Rational spectral transformations have also been investigated in connection with classes of forms characterized by algebraic equations satisfied by their Stieltjes functions. An important example is provided by the forms of the third degree, whose Stieltjes functions satisfy a cubic algebraic equation with polynomial coefficients. In \cite{BenSalahMarcellanKhalfallah2022}, Ben Salah, Marcell\'an, and Khalfallah introduced the notion of a primitive triple
associated with a strict third-degree form and established a simplification criterion for its defining cubic equation. They also proved that the class of
third-degree forms is stable under rational spectral transformations. As a consequence, they obtained stability results for several standard operations on forms.\\

The stability problem for Laguerre-Hahn forms is naturally related to these developments, although the underlying equation is differential rather than algebraic. Indeed, a rational fractional transformation of a solution of a Riccati equation leads to another Riccati equation. The preservation of the Laguerre-Hahn character under rational spectral transformations is consistent with the general results of Zhedanov \cite{Zhedanov}. In this setting, it is useful to determine the polynomial coefficients of the transformed Riccati equation explicitly in terms of the initial coefficients and the entries of the transformation matrix. Such expressions make it possible to investigate particular transformations, compare different representations, and study compositions within a unified algebraic framework.\\

It is also worth emphasizing that the coefficients of the Riccati equation \eqref{Ric_Eq} provide the initial conditions for the recurrence relations defining the polynomial coefficient sequences $\{C_n(x)\}_{n\geq 0}$ and $\{D_n(x)\}_{n\geq 0}$, appearing in several structure relations satisfied by Laguerre–Hahn orthogonal polynomials. One such relation is given by
$$
A(x) P_{n+1}'(x) - B(x) P_n^{(1)} (x) = \frac{1}{2}\big(C_{n+1}(x) - C(x)\big) P_{n+1} (x)
- \gamma_{n+1} D_{n+1} (x) P_n (x), \quad n \geq 0.   
$$
These sequences play a fundamental role in constructive and algorithmic approaches to deriving second-order linear differential equations for semiclassical orthogonal polynomials \cite{Maroni-1991}, fourth-order linear differential equations for Laguerre–Hahn orthogonal polynomials \cite{Article1}, and, more generally, higher-order linear differential equations for the latter (see \cite{Article4}). Consequently, the explicit determination of the Riccati coefficients associated with the transformed forms constitutes a key step in investigating the differential properties of the corresponding transformed orthogonal polynomial sequences.\\

The purpose of the present paper is to develop a constructive and unified treatment of rational spectral transformations within the Laguerre-Hahn class. We establish the stability of this class under general rational spectral transformations and derive explicit expressions for the polynomial coefficients of the transformed Riccati equation. The converse implication is also considered, showing that the Laguerre-Hahn character is preserved in both directions under the appropriate nondegeneracy and regularity assumptions.\\

Particular attention is devoted to the matrix representation of rational spectral transformations. This approach makes it possible to express the coefficients of the transformed Riccati equation directly in terms of those of the initial equation and the polynomial matrix associated with the transformation.
Furthermore, it provides a convenient framework for handling compositions of several transformations. In this setting, the final Riccati equation can be obtained directly from the product of the corresponding transfer matrices and the coefficients of the initial Riccati equation, without the need to derive the Riccati equation associated with each individual transformation.\\

As consequences of the general stability theorem, we examine several familiar transformations of forms. These include associated and co-recursive forms, perturbations of recurrence coefficients, inverse forms, Christoffel and Geronimus transformations, and modifications involving Dirac masses and their derivatives. The corresponding Stieltjes relations allow the general formulas to be specialized to each transformation.
We also discuss the semiclassical case, with particular attention to linear spectral transformations and the preservation of the semiclassical character.

The constructive nature of the formulas makes them suitable for symbolic computations. In this direction, we introduce the algorithm RIEQ-RST-LH, which was implemented in  {\it Mathematica$^{\circledR}$}, for calculating the polynomial coefficients of the Riccati equation associated with a rational spectral transformation. The algorithm also incorporates factorization, simplification, and symbolic verification of the resulting expressions. Its matrix formulation allows successive transformations to be handled within the same framework.

To illustrate the method, we consider examples arising from Bessel forms. For each example, the initial Riccati equation and the selected rational spectral transformation provide the input data for the algorithm. The resulting polynomial coefficients are then obtained explicitly and simplified whenever possible.
These applications illustrate how the theoretical stability formulas can be used to construct and study transformed Laguerre-Hahn forms.\\

The paper is organized as follows. In Section~\ref{section2}, we recall the basic definitions and results concerning orthogonal polynomials, forms, formal Stieltjes functions, and Laguerre-Hahn forms. We also introduce
rational spectral transformations and their matrix representations, together with the particular transformations used throughout the paper. Section~\ref{section3} is devoted to the main stability theorem, including explicit formulas for the coefficients of the transformed Riccati equation. In Section~\ref{section4}, we derive consequences for particular spectral transformations and discuss the semiclassical case. Section~\ref{section5} extends the results to compositions of rational spectral transformations. In Section~\ref{section6}, we present the algorithm RIEQ-RST-LH for the symbolic computation of transformed Riccati equations. Section~\ref{section7} contains applications to classical Bessel and Laguerre-Hahn forms of class 0 analogous to Bessel Case 1. The paper ends with some concluding remarks.

\section{Notation and Preliminaries}\label{section2}
In this section, we recall the algebraic framework for orthogonal polynomials and Laguerre-Hahn forms. We also collect the rational spectral transformations needed in the sequel.

\subsection{Basic tools}
Let $\mathcal P$ denote the vector space of polynomials with complex coefficients and $\mathcal P'$ its algebraic dual space. The elements of $\mathcal P'$ are called forms (or linear functionals). The duality is denoted by $\langle\cdot,\cdot\rangle$. For $u\in\mathcal P'$, the moments of $u$ are
\[
(u)_n=\langle u,x^n\rangle,\qquad n\geq0.
\]
The sequence $\{(u)_n\}_{n\geq0}$ uniquely determines $u$.

A polynomial sequence (PS) $\{P_n\}_{n\geq0}$ satisfies $\deg P_n=n$ for all $n\geq0$. It is monic (MPS) if each $P_n$ has leading coefficient one. Every MPS admits a unique dual sequence $\{u_n\}_{n\geq0}\subset\mathcal P'$ such that
\begin{equation}\label{SucDual}
\langle u_n,P_m\rangle=\delta_{n,m},\qquad n,m\geq0.
\end{equation}
A sequence $\{v_n\}_{n\geq0}$ is normalized when $(v_n)_n=1$ and $(v_n)_m=0$ for $0\leq m<n$. The dual sequence is normalized, and $u_0$ is the canonical form of $\{P_n\}_{n\geq0}$.

We now introduce some operations on $\mathcal{P'}$ following \cite{Maroni-1991}.  
For $c \in \mathbb{C},~ f,p \in \mathcal{P}$, and $u \in \mathcal{P'}$, we define
\begin{eqnarray}
&&\langle fu, p \rangle = \langle u, fp \rangle, \quad
\langle u', p \rangle = -\langle u, p' \rangle,  \notag \\
&&\langle (x-c)^{-1}u, p \rangle = \langle u, \theta_c p \rangle
= \left\langle u, \frac{p(x)-p(c)}{x-c} \right\rangle. \label{thetac}
\end{eqnarray}
Given $f\in\mathcal P$ and $u\in\mathcal P'$, the right product of $u$ by $f$ is defined by
\begin{equation}\label{rpd}
(uf)(x):=
\left\langle u,
\frac{xf(x)-\zeta f(\zeta)}{x-\zeta}
\right\rangle.
\end{equation}
Using this operation, the Cauchy product of two forms $u,v\in\mathcal P'$ is defined by
\[
\langle uv,f\rangle:=\langle u,vf\rangle,
\qquad f\in\mathcal P.
\]
In addition, we make use of the formal Stieltjes function associated with $u\in\mathcal P'$, defined by \cite{Maroni-1991}
\[
S(u)(z):=-\sum_{n\geq0}\frac{(u)_n}{z^{n+1}},
\]
which provides an alternative representation of the moment sequence $\{(u)_n\}_{n\geq0}$. Since the moments uniquely determine $u$, the formal Stieltjes function $S(u)$ does so as well.

The following identities are useful (see \cite{Maroni-1991}):
\begin{align}
S(fu)(z)&=f(z)S(u)(z)+(u\theta_0f)(z),\label{eq:Stieltjes-polynomial}\\
S(uv)(z)&=-zS(u)(z)S(v)(z).\label{eq:Stieltjes-Cauchy}
\end{align}

A form $u$ is regular (or quasi-definite) if there exists a PS $\{P_n\}_{n\geq0}$ and nonzero complex numbers $r_n$ such that
\[
\langle u,P_nP_m\rangle=r_n\delta_{n,m},\qquad n,m\geq0,
\]
where $\delta_{n,m}$ denotes the Kronecker symbol. In this case, we say that $\{P_n\}_{n\geq0}$ is orthogonal with respect to $u$.
We shall assume that $u$ is normalized, $(u)_0=1$, and that the orthogonal polynomials are monic (MOPS). By Favard's theorem \cite{Chihara-1978}, the sequence $\{P_n\}_{n\geq0}$ satisfies the fundamental recurence relation
\begin{align}
P_0(x)&=1,\qquad P_1(x)=x-\beta_0,\label{ic_TTRR}\\
P_{n+2}(x)&=(x-\beta_{n+1})P_{n+1}(x)-\gamma_{n+1}P_n(x),\quad n\geq0,\label{TTRR}
\end{align}
where $\beta_n\in\mathbb C$ and $\gamma_{n+1}\in\mathbb C\setminus\{0\}$. Moreover, 
\[
\beta_n=\frac{\langle u,xP_n^2\rangle}{r_n},\qquad \gamma_{n+1}=\frac{r_{n+1}}{r_n}.
\]

\subsection{Laguerre-Hahn forms}
\label{subsec:Laguerre-Hahn}

We now recall the definition of Laguerre-Hahn forms and some of their main characterizations. These results will be useful for the stability properties considered in the following sections.

\begin{definition}\cite{Dzoumba-these-1985,Magnus-1983,Maroni-1991}
A regular form $u\in\mathcal P'$, normalized by $(u)_0=1$, is called a \emph{Laguerre-Hahn form} if its formal Stieltjes function satisfies a polynomial Riccati equation 
\begin{equation}\label{Riccati}
A(z)S'(u)(z)=B(z)S^2(u)(z)+C(z)S(u)(z)+D(z),
\end{equation}
where $A,B,C,D\in\mathcal P$ and $A\not\equiv0$.
The corresponding sequence of monic orthogonal polynomials is called a \emph{Laguerre-Hahn sequence}.
\end{definition}

\begin{remark}\cite{Maroni-1991}
When $A\not\equiv0$, it can be chosen monic, and we write $A=\Phi$. A Laguerre-Hahn form is called \emph{semiclassical} if it admits a Riccati equation of the form \eqref{Riccati} with $B=0$; otherwise it is called \emph{strict Laguerre-Hahn}. In particular, the distinction concerns the existence of such a representation, since the coefficients of a Riccati equation are not unique. The degenerate case $A=0$ leads to a polynomial quadratic relation for $S(u)$ and corresponds to \emph{second-degree forms}, which will be considered separately when needed.
\end{remark}

Besides the Riccati equation, Laguerre-Hahn forms admit a functional characterization and a structure relation for their orthogonal polynomials. We recall these equivalent formulations below.

\begin{proposition}\cite{Alaya-Maroni,Bouakkaz-Maroni-1991,Dini-these-1988,Maroni-1991}
\label{prop:LH-characterizations}
Let $u$ be a normalized regular form and let $\{P_n\}_{n\geq0}$ be its MOPS. The following assertions are equivalent:
\begin{enumerate}
\item[\textup{(i)}] The form $u$ is Laguerre-Hahn and $S(u)$ satisfies \eqref{Riccati} with $A=\Phi$.
\item[\textup{(ii)}] The form $u$ satisfies the functional equation
\begin{equation}\label{Laguerre-Hahn-EF}
(\Phi u)'+\psi u+B(x^{-1}u^2)=0,
\end{equation}
where $\Phi,\psi,B\in\mathcal P$ and the coefficients of
\eqref{Riccati} are related by
\begin{align}
C&=-\Phi'-\psi,\label{eq:LH-C}\\
D&=-(u\theta_0\Phi)'-(u\theta_0\psi)
   -(u^2\theta_0^2B).\label{eq:LH-D}
\end{align}
\item[\textup{(iii)}] The polynomials $P_n$ satisfy a structure relation
\begin{equation}\label{Dini_St_Rel}
\Phi(x)P_{n+1}'(x)-B(x)P_n^{(1)}(x)
=\sum_{\nu=n-s}^{n+d}\theta_{n,\nu}P_\nu(x),
\qquad n\geq s+1,
\end{equation}
where $\{P_n^{(1)}\}_{n\geq0}$ denotes the first associated
polynomial sequence and
\[
d=\max\{\deg\Phi,\deg B\},\qquad
s=\max\{\deg\psi-1,d-2\}.
\]
\end{enumerate}
\end{proposition}

The functional equation \eqref{Laguerre-Hahn-EF} is not unique. Indeed, if it holds for $\Phi,\psi,B$, then for every $\chi\in\mathcal P$,
\[
(\chi\Phi u)'+(\chi\psi-\chi'\Phi)u
 +(\chi B)(x^{-1}u^2)=0.
\]
This freedom in the choice of the coefficients leads to the notion of class, which measures the minimal degree of a functional equation satisfied by the form.

\begin{definition}\cite{Alaya-Maroni,Bouakkaz-Maroni-1991}
\label{def:LH-class}
The \emph{class} of a Laguerre-Hahn form $u$ is the nonnegative integer
\begin{equation}\label{eq:LH-class}
\operatorname{class}(u)=
\min_{(\Phi,\psi,B)}
\max\bigl\{\deg\psi-1,\max\{\deg\Phi,\deg B\}-2\bigr\},
\end{equation}
where the minimum is taken over all polynomial triples $(\Phi,\psi,B)$ for which \eqref{Laguerre-Hahn-EF} holds.
\end{definition}

For the determination of the class, it is important to know whether a given functional equation can be simplified. The following criterion is particularly convenient when the Riccati coefficients are available.

\begin{proposition}\cite{Alaya-Maroni,Bouakkaz-Maroni-1991}
\label{proposition-simplification}
Suppose that $u$ satisfies \eqref{Laguerre-Hahn-EF} with $\Phi\not\equiv0$, and set
\begin{equation}\label{s_class_LH}
s=\max\bigl\{\deg\psi-1,
\max\{\deg\Phi,\deg B\}-2\bigr\}.
\end{equation}
Then $s$ is the class of $u$ if and only if
\[
\prod_{c\in\mathcal Z_\Phi}
\Bigl(
|\Phi'(c)+\psi(c)|+|B(c)|+
\bigl|\langle u,\theta_c^2\Phi+\theta_c\psi
             +u\theta_0\theta_c B\rangle\bigr|
\Bigr)\ne0,
\]
where $\mathcal Z_\Phi$ is the set of distinct zeros of $\Phi$.
\end{proposition}

\begin{corollary}\cite{Alaya-Maroni}
\label{cor:LH-class-Riccati}
Let $u$ satisfy \eqref{Riccati} with $A=\Phi\not\equiv0$, and let $s$ be given by \eqref{s_class_LH}, where $\psi=-\Phi'-C$. Then $s$ is the class of $u$ if and only if the polynomials $\Phi,B,C,D$ have no common nonconstant factor; equivalently,
\[
\prod_{c\in\mathcal Z_\Phi}
\bigl(|B(c)|+|C(c)|+|D(c)|\bigr)\ne0.
\]
\end{corollary}

\begin{remark}
The preceding criteria identify whether the functional equation is minimal. In particular, if its coefficients admit a common factor $x-c$ that can be cancelled, the resulting functional equation has smaller degree and the class is at most $s-1$.
\end{remark}

We finally recall that the Laguerre-Hahn property and the class are invariant under a nondegenerate affine change of variable.

\begin{proposition}\cite{Bouakkaz-these,Bouakkaz-Maroni-1991,Dini-these-1988}
\label{prop:LH-affine}
Let $u$ be a Laguerre-Hahn form of class $s$ satisfying \eqref{Laguerre-Hahn-EF}, and let $a\in\mathbb C\setminus\{0\}$, $b\in\mathbb C$. Then the shifted form $\widetilde u=(h_{a^{-1}}\circ\tau_{-b})u$ is also a Laguerre-Hahn form of class $s$ and satisfies
\[
(\widetilde\Phi\,\widetilde u)'
+\widetilde\psi\,\widetilde u
+\widetilde B(x^{-1}\widetilde u^2)=0,
\]
where
\[
\widetilde\Phi(x)=a^{-\deg\Phi}\Phi(ax+b),\quad
\widetilde\psi(x)=a^{1-\deg\Phi}\psi(ax+b),\quad
\widetilde B(x)=a^{-\deg\Phi}B(ax+b).
\]
\end{proposition}

Consequently, affine changes of variable preserve both the Laguerre-Hahn character and the class. In particular, such changes may be used to relocate the zeros of $\Phi$ when studying specific families of Laguerre-Hahn forms.

\subsection{Rational spectral transformations}
\label{subsec:rational-spectral-transformations}

Let $u\in\mathcal P'$ be a form with formal Stieltjes function
\begin{equation}\label{eq:rst-Stieltjes}
S(u)(z)=-\sum_{n\geq0}\frac{(u)_n}{z^{n+1}}.
\end{equation}
A rational spectral transformation \cite{Zhedanov} of $S(u)$ is a new formal Stieltjes function $S(v)$ defined by
\begin{equation}\label{eq:rst-transformation}
S(v)(z)=
\frac{a(z)S(u)(z)+b(z)}
     {c(z)S(u)(z)+d(z)},
\end{equation}
where $a(z)$, $b(z)$, $c(z)$, and $d(z)\in\mathcal P$ are coprime  polynomials satisfying
\[
a(z)d(z)-b(z)c(z)\not\equiv0.
\]

The polynomials $a(z)$, $b(z)$, $c(z)$, and $d(z)$ are chosen so that the transformed function $S(v)$ preserves the
asymptotic behavior at infinity of the initial Stieltjes function $S(u)$. Accordingly, $S(v)$
has the formal expansion
\begin{equation}\label{eq:rst-transformed-Stieltjes}
S(v)(z)=-\sum_{n\geq0}\frac{(v)_n}{z^{n+1}},
\end{equation}
where $\{(v)_n\}_{n\geq0}$ is the moment sequence of the transformed form $v$.

In this case, we say that $v$ is a rational spectral transformation of $u$, and we write
\begin{equation}\label{eq:rst-notation}
v=\mathcal T_M(u),
\end{equation}
where
\begin{equation}\label{eq:rst-matrix}
M(z)=
\begin{pmatrix}
a(z)&b(z)\\
c(z)&d(z)
\end{pmatrix},
\qquad
\det M(z)\not\equiv0.
\end{equation}

When $c(z)\not\equiv 0$, the rational spectral transformation \eqref{eq:rst-transformation} is said to be
\emph{linear}. The Christoffel and Geronimus transformations are two fundamental examples of linear spectral transformations (see \cite{Bueno,Yoon}). Moreover, these transformations generate the family of linear spectral transformations \cite{Zhedanov}. In general, the coefficients of the polynomials $a(z)$, $b(z)$, $c(z)$, and $d(z)$ may depend on the moments $\{(u)_n\}_{n\geq0}$ of the initial form.
Consequently, rational spectral transformations of forms do not, in general, constitute an algebraic group. Nevertheless, such transformations can be composed whenever they are well defined, and each nondegenerate fractional-linear relation admits a reciprocal relation. More generally, rational spectral transformations are generated by linear spectral transformations, associated and anti-associated transformations \cite{Zhedanov}. The composition of rational spectral transformations will be investigated later in a general setting.

\subsection{The $r$th order associated form } 
Let  $\{ P_n^{(1)}\}_{n\geq0}$ be the sequence of associated polynomials of first order for the sequence of monic polynomials  $\{ P_n\}_{n\geq0}$ orthogonal with respect to a normalized form $u$. It is well known, see \cite{Chihara-1978,Maroni-1991,second-order, Walter}, that
$$
 P_n^{(1)}(x):=(u\theta_0P_{n+1})(x)=\bigg\langle  u,\frac{P_{n+1}(x)- P_{n+1}(\xi)}{x-\xi}  \bigg\rangle.
$$
More generally, the sequence of associated polynomials of order $(r+1)$, $r\geq 1,$ see  \cite{Chihara-1978,Maroni-1991}, is defined by iteration
$$
 P_n^{(r+1)}(x)=\big(  P_n^{(r)} \big)^{(1)}(x),~~~~ u_n^{(r+1)}=\big(  u_n^{(r)} \big)^{(1)},~~~~n, r \geq 0.
$$

If $\{ P_n\}_{n\geq0}$ is a MOPS with respect to the form $u$, then for $r\in\mathbb{N}$, the  associated sequence of polynomials of order $r$  $\left\{ P_n^{(r)}\right\}_{n\geq0}$ is also orthogonal with respect to a form $u^{(r)}$ and satisfies the recurrence relation \cite{Maroni-1991}
\begin{eqnarray}
&&P_0^{(r)}(x)=1, ~~~~P_1^{(r)}(x)=x-\beta_0^{(r)},\label{ic_TTRR_ass}\\
&&P_{n+2}^{(r)}(x)=(x-\beta_{n+1}^{(r)})P_{n+1}^{(r)}(x)-\gamma_{n+1}^{(r)}P_n^{(r)}(x),~~~~n\geq0,
\label{TTRR_ass}
\end{eqnarray}
where 
\begin{equation}\label{RCO_ass}
\beta_{n}^{(r)}=\beta_{n+r},~\gamma_{n+1}^{(r)}=\gamma_{n+1+r},~n\geq0.
\end{equation} 
For the two sequences of associated polynomials of consecutive orders $r$ and $r+1$, the following relation holds \cite{Maroni-1991}
\begin{equation}
\label{PE}
P_{n+1}^{(r+1)}(x)P_{n+1}^{(r)}(x)-P_{n+2}^{(r)}(x)P_{n}^{(r+1)}(x)=\prod_{\nu=0}^{n}{\gamma_{\nu+r+1}},~~~~n\geq0,
\end{equation}
as well as, for $r\geq 1$,

\begin{equation}
\label{PR}
P_{n}^{(r)}(x)= \bigg\langle  P_{r-1}u,\frac{P_{n+r}(x)- P_{n+r}(\xi)}{x-\xi}  \bigg\rangle.
\end{equation}

The Stieltjes function of the first associated form satisfies
\begin{equation}\label{eq:associated-first-matrix}
\gamma_1 S(u^{(1)})(z)=-\frac{1}{S(u)(z)}-(z-\beta_0).
\end{equation}
Thus its fractional-linear matrix is
\[
M^{(1)}(z)=\begin{pmatrix}-(z-\beta_0)&-1\\\gamma_1&0\end{pmatrix},
\qquad \det M^{(1)}(z)=\gamma_1\ne0.
\]
More generally, for every $r\geq0$, the Stieltjes function of the $(r+1)$-th associated form satisfies \cite{Maroni-1991}
\begin{equation}\label{eq:associated-r-Stieltjes}
S(u^{(r+1)})(z)=
\frac{
P_{r+1}(z)S(u)(z)+P_r^{(1)}(z)
}{
-\gamma_{r+1}P_r(z)S(u)(z)
-\gamma_{r+1}P_{r-1}^{(1)}(z)
},
\end{equation}
where $P_{-1}^{(1)}=0$.

Consequently, the corresponding rational spectral transformation is represented by the polynomial matrix
\begin{equation}\label{eq:associated-r-matrix}
M^{(r)}(z)=
\begin{pmatrix}
P_{r+1}(z) & P_r^{(1)}(z)\\
-\gamma_{r+1}P_r(z)
&-\gamma_{r+1}P_{r-1}^{(1)}(z)
\end{pmatrix}.
\end{equation}
Using \eqref{PE}, we obtain
\[
\det M^{(r)}(z)
=\gamma_{r+1}
\left(
P_rP_r^{(1)}
-P_{r+1}P_{r-1}^{(1)}
\right)
=\prod_{\nu=0}^{r}\gamma_{\nu+1}
\neq0.
\]

\subsection{The co-recursive form} 
Let $\mu$ be a complex number, $u$ a regular form and $\left\{P_{n}\right\}_{n\geq 0}$ be its corresponding MOPS satisfying \eqref{TTRR}. We define the co-recursive sequence of polynomials  $\left\{P_{n}(\mu;0)\right\}_{n \geq 0}$ of $\left\{P_{n}\right\}_{n \geq 0}$ as the family of monic polynomials satisfying the following second-order recurrence relation \cite[Definition 4.2]{Maroni-1991}
\begin{eqnarray}
&&{P_{0}(\mu;0)(x)=1, \quad P_{1}(\mu;0)(x)=x-\beta_{0}-\mu}, \label{ic_TTRR_corec}\\
&&{P_{n+2}(\mu;0)(x)=\left(x-\beta_{n+1}\right) P_{n+1}(\mu;0)(x)-\gamma_{n+1} P_{n}(\mu;0)(x), \quad n \geq 0}.
\label{TTRR_corec}
\end{eqnarray}
This family of polynomials has been introduced in \cite{Chihara1}.
Denoting by $u(\mu;0)$ its corresponding regular form, it is well known  (see \cite[Equation (4.14)]{Maroni-1991}) that
$$
u(\mu;0)=u\left(\delta-\mu x^{-1} u\right)^{-1}.
$$
Consequently, the co-recursive transformation is characterized by the following Stieltjes relation and its corresponding polynomial matrix:
\[
S(u(\mu;0))(z)=\frac{S(u)(z)}{1+\mu S(u)(z)},\qquad
M(\mu;0)(z)=\begin{pmatrix}1&0\\\mu&1\end{pmatrix}.
\]

\subsection{The $r$-perturbed form} 
Let  $\displaystyle\left\{\widetilde{P}_n\right\}_{n\geq0}$ be the $r$-perturbed sequence of a MOPS $\{ P_n\}_{n\geq0}$ defined by \cite{Maroni-1991}
\begin{eqnarray}
&&\widetilde{P}_0(x)=1, ~~~~\widetilde{P}_1(x)=x-\widetilde{\beta}_0, \label{ic_TTRR_per}\\
&&\widetilde{P}_{n+2}(x)=(x-\widetilde{\beta}_{n+1})\widetilde{P}_{n+1}(x) -\widetilde{\gamma}_{n+1} \widetilde{P}_n(x), ~~~~n\geq0,  \label{TTRR_per}
\end{eqnarray}
where
\begin{equation} 
\label{beta}
\begin{split}
&\widetilde{\beta}_0=\beta_0+\mu_0,\\
&\widetilde{\beta}_n=\beta_n+\mu_n,~~~~\mu_n\in\mathbb{C};~~~~\widetilde{\gamma}_{n}=\lambda_n\gamma_n, ~~\widetilde{\gamma}_{n}\in\mathbb{C}-\{0\},~~1\leq n\leq r,\\
&\widetilde{\beta}_n=\beta_n,~~~~\widetilde{\gamma}_{n}=\gamma_n,~~~~n\geq r+1.
\end{split}
\end{equation}
Either $\mu_r\neq0$ or $\lambda_n\neq1$. Thus, the co-recursive case corresponds to the perturbed case of order $0$. With the notations $\mu:=(\mu_1,..., \mu_r),~ \lambda:=(\lambda_1,...,\lambda_r),~ r\geq1$, we write
$$
\widetilde{P}_{n}(x)=P_n\left(\mu_0;\,{\mu\atop\lambda}\,;r\right)(x), ~~n\geq0,
$$
and the sequence  $\{ \widetilde{P}_n\}_{n\geq0}$ is orthogonal with respect to the perturbed form $\widetilde{u}:=u\left(\mu_0;\,{\mu\atop\lambda}\,;r\right)$ given by \cite{Maroni-1991}
\begin{equation}
\label{2.9}
S(\widetilde{u})(z)=-\frac{U_r(z)+V_r(z)S(u)(z)}{X_r(z)+Y_r(z)S(u)(z)},
\end{equation}
with  transfer polynomials
\begin{equation}
\label{prelim:ET}
\begin{split}
&U_r(z)=\gamma_r\Big\{\widetilde{P}_{r-1}^{(1)}(z){P}_{r-2}^{(1)}(z)-\lambda_r{P}_{r-1}^{(1)}(z)\widetilde{P}_{r-2}^{(1)}(z)\Big\}-\mu_r{P}_{r-1}^{(1)}(z)\widetilde{P}_{r-1}^{(1)}(z),\\
&V_r(z)=\gamma_r\Big\{\widetilde{P}_{r-1}^{(1)}(z){P}_{r-1}(z)-\lambda_r{P}_{r}(z)\widetilde{P}_{r-2}^{(1)}(z)\Big\}-\mu_r{P}_{r}(z)\widetilde{P}_{r-1}^{(1)}(z),\\
&X_r(z)=\gamma_r\Big\{\widetilde{P}_{r}(z){P}_{r-2}^{(1)}(z)-\lambda_r{P}_{r-1}^{(1)}(z)\widetilde{P}_{r-1}(z)\Big\}-\mu_r{P}_{r-1}^{(1)}(z)\widetilde{P}_{r}(z),\\
&Y_r(z)=\gamma_r\Big\{\widetilde{P}_{r}(z){P}_{r-1}(z)-\lambda_r{P}_{r}(z)\widetilde{P}_{r-1}(z)\Big\}-\mu_r{P}_{r}(z)\widetilde{P}_{r}(z),
\end{split}
\end{equation}
where $\{\widetilde{P}_{n}^{(1)}\}_{n\geq0}$ is the sequence of the associated polynomials of the first order of the sequence of perturbed polynomials  $\{\widetilde{P}_{n}\}_{n\geq0}$. As usual, we suppose that $P_n(x)=0$, $P_n^{(r)}(x)=0$, $\widetilde{P}_{n}(x)=0$ and $\widetilde{P}_{n}^{(1)}(x)=0$ for $n<0$.

Consequently, the $r$-perturbation transformation is represented by the polynomial matrix
\begin{equation}\label{matrix-pert}
M\left(\mu_0;\,{\mu\atop\lambda}\,;r\right)(z)=\begin{pmatrix}-V_r(z)&-U_r(z)\\Y_r(z)&X_r(z)\end{pmatrix}.
\end{equation}

\subsection{The inverse form} 
Let $u$ be a regular form and  $\left\{P_{n}\right\}_{n \geq 0}$ its corresponding MOPS satisfying \eqref{TTRR}.
The form $u$ has an inverse for the Cauchy product if and only if $(u)_0\neq0$, and then $u u^{-1}=\delta$. The inverse form of $u$ satisfies \cite[Equation (5.27)]{Maroni-1991}
$$
x^2u^{-1}=-\gamma_1u^{(1)},
$$
which readily gives \cite{Alaya+M}
\begin{equation}\label{u-1}
u^{-1}=\delta-\left(u^{-1}\right)_1\delta'-\gamma_1x^{-2}u^{(1)}.
\end{equation}
In general, the form $u^{-1}$ given by \eqref{u-1} is regular if and only if $\Delta_n\neq0,~n\geq0$, with
$$
\Delta_n=\left\langle u^{(1)}, \left( P_{n}^{(1)}\right)^2\right\rangle\left( \gamma_1+\sum_{\nu=0}^{n}{\frac{\left(\gamma_1P_{\nu-1}^{(2)}(0)-\left(u^{-1}\right)_1P_{\nu}^{(1)}(0) \right)^2}{\left\langle u^{(1)}, \left( P_{\nu}^{(1)}\right)^2\right\rangle}}\right),~~n\geq0.
$$
Moreover, the inverse transformation is represented by the following Stieltjes relation and its corresponding polynomial matrix \cite{BenSalahMarcellanKhalfallah2022}:
\begin{equation}\label{matrix-inverse}
S(u^{-1})(z)=\frac{1}{z^2S(u)(z)},\qquad
M_{-1}(z)=\begin{pmatrix}0&1\\z^2&0\end{pmatrix}.
\end{equation}

\subsection{Christoffel and Geronimus transformations}
Both the Christoffel and Geronimus modifications provide linear rational spectral transformations. We recall their Stieltjes relations and corresponding matrix representations.

Let $p\in\mathcal P$ be nonzero and $k=\langle u,p\rangle\neq0$. For the normalized Christoffel transform $kv=p(z)u$, see \cite{BenSalahMarcellanKhalfallah2022},
\begin{equation}\label{matrix-Christoffel}
S(v)(z)=\frac{p(z)S(u)(z)+(u\theta_0p)(z)}{k},\qquad
M^C(p)(z)=\begin{pmatrix}p(z)&(u\theta_0p)(z)\\0&k\end{pmatrix}.
\end{equation}
For a normalized Geronimus transform $v$ satisfying $q(z)v=\kappa u$, with $q\in\mathcal P$ nonzero and $\kappa\neq0$, see \cite{BenSalahMarcellanKhalfallah2022},
\begin{equation}\label{matrix-Geronimus}
S(v)(z)=\frac{\kappa S(u)(z)-(v\theta_0q)(z)}{q(z)},\qquad
M^G(q)(z)=\begin{pmatrix}\kappa&-(v\theta_0q)(z)\\0&q(z)\end{pmatrix}.
\end{equation}
The regularity of $v$ is an additional assumption.

\subsection{Addition of a Dirac mass and its derivative}
Adding a Dirac mass or its distributional derivative to a form also leads to a linear rational spectral transformation. Indeed, the corresponding Stieltjes functions are obtained by adding explicit rational functions.

For $v=u+\mu\delta_\beta$ and $w=u+\mu\delta_\beta'$, $\mu, \beta\in\mathbb{C}$, the formal Stieltjes relations and transfer matrices are \cite{BenSalahMarcellanKhalfallah2022}
\begin{equation}\label{matrix-d1}
S(v)(z)=S(u)(z)-\frac{\mu}{z-\beta},\qquad
M_{\mu\delta_\beta}(z)=\begin{pmatrix}z-\beta&-\mu\\0&z-\beta\end{pmatrix},
\end{equation}

\begin{equation}\label{matrix-d2}
S(w)(z)=S(u)(z)+\frac{\mu}{(z-\beta)^2},\qquad
M_{\mu\delta_\beta'}(z)=\begin{pmatrix}(z-\beta)^2&\mu\\0&(z-\beta)^2\end{pmatrix}.
\end{equation}
These forms are not necessarily normalized or regular.

\section{Main stability theorem}
\label{section3}
In this section, we establish our main stability result for Laguerre-Hahn forms under rational spectral transformations and provide explicit formulas for the transformed Riccati coefficients. Particular attention is given to the semiclassical case under linear rational spectral transformations.

\begin{theorem}[Stability of Laguerre-Hahn Forms under Rational Spectral Transformations]
\label{thm:main}
Let $u$ and $v$ be two regular forms in $\mathcal{P}'$. Suppose that their formal Stieltjes functions are related by a rational spectral transformation
\begin{equation}
S(v)(z)=\frac{a(z)S(u)(z)+b(z)}{c(z)S(u)(z)+d(z)},
\label{RST}
\end{equation}
where $a(z)$, $b(z)$, $c(z)$, and $d(z)\in \mathcal{P}$ and $a(z)d(z)-b(z)c(z)\neq 0$, i.e., $v=\mathcal T_M(u)$, with $M=\begin{pmatrix}a(z)&b(z)\\c(z)&d(z)\end{pmatrix}$.

Then $u$ is a Laguerre-Hahn form if and only if $v$ is a Laguerre-Hahn form.

Moreover, if $u$ satisfies the Riccati equation
\begin{equation}
A(z)S'(u)(z)=B(z)S^2(u)(z)+C(z)S(u)(z)+D(z),
\label{Riccati-0}
\end{equation}
then $v$ satisfies
\begin{equation}
\widetilde{A}(z)S'(v)(z)=\widetilde{B}(z)S^2(v)(z)+\widetilde{C}(z)S(v)(z)+\widetilde{D}(z),
\label{Riccati-new}
\end{equation}
with
\begin{equation}
\begin{aligned}
\widetilde{A} &= A\,(ad-bc),\quad 
\widetilde{B} = A(cd'-dc')+B d^2-C cd+D c^2,\\[4pt]
\widetilde{C} &= A(a'd-ad'+bc'-b'c)-2B bd+C(ad+bc)-2D ac,\quad
\widetilde{D} &= A(ab'-a'b)+B b^2-C ab+D a^2.
\end{aligned}
\label{New-ceff-tilde}
\end{equation}
In particular, $\widetilde A\not\equiv0$ whenever $A\not\equiv0$ and $ad-bc\not\equiv 0$.
\end{theorem}
\begin{proof}
Set $S_u:=S(u)$ and $S_v:=S(v)$. From \eqref{RST}, we have
\[
(cS_u+d)S_v=aS_u+b,
\]
which yields
\begin{equation}\label{Su}
S_u=\frac{b-dS_v}{cS_v-a}.
\end{equation}
Let
\[
N:=b-dS_v,\qquad M:=cS_v-a.
\]
Then $S_u=N/M$. Differentiating gives
\begin{equation}\label{Su'}
S_u'=\frac{N'M-NM'}{M^2}.
\end{equation}
Substituting \eqref{Su} and \eqref{Su'} into the Riccati equation \eqref{Riccati-0}, and multiplying by $M^2$, we obtain
\begin{equation}\label{eq-7}
A(N'M-NM')=BN^2+CNM+DM^2.
\end{equation}
A direct computation gives
\begin{equation}\label{eq-8}
N'M-NM'
= (ad-bc)S_v' + (dc'-d'c)S_v^2 + (b'c-bc'+ad'-a'd)S_v + (a'b-ab'),
\end{equation}
where the terms in $S_vS_v'$ cancel identically.\\
Expanding
$$
N^2=b^2-2bdS_v+d^2S_v^2,\quad
M^2=a^2-2acS_v+c^2S_v^2,\quad
NM=-cdS_v^2+(ad+bc)S_v-ab,
$$
we get
\begin{align}
BN^2+CNM+DM^2
=& \big(Bd^2-Ccd+Dc^2\big)S_v^2 \nonumber\\
&+\big({-2Bbd}+C(ad+bc)-2Dac\big)S_v
+\big(Bb^2-Cab+Da^2\big).\label{eq-9}
\end{align}
Substituting \eqref{eq-8} and \eqref{eq-9} into \eqref{eq-7} and moving the terms not involving $S_v'$ to the right-hand side and collecting powers of $S_v$ yields
\[
\widetilde{A}S_v'=\widetilde{B}S_v^2+\widetilde{C}S_v+\widetilde{D},
\]
with $\widetilde A,\widetilde B,\widetilde C,\widetilde D$ as in \eqref{New-ceff-tilde}. Indeed
\begin{align*}
\widetilde A &= A(ad-bc),\\
\widetilde B &= \big(Bd^2-Ccd+Dc^2\big) - A(dc'-d'c)
= A(cd'-dc')+Bd^2-Ccd+Dc^2,\\
\widetilde C &= \big({-2Bbd}+C(ad+bc)-2Dac\big) - A(b'c-bc'+ad'-a'd)\\
&= A(a'd-ad'+bc'-b'c)-2Bbd+C(ad+bc)-2Dac,\\
\widetilde D &= \big(Bb^2-Cab+Da^2\big) - A(a'b-ab')= A(ab'-a'b)+Bb^2-Cab+Da^2.
\end{align*}
Since $A\neq0$ and $ad-bc\neq0$, we have $\widetilde{A}\neq0$. Hence $v$ satisfies a Riccati equation, so it is a Laguerre-Hahn form.

Conversely, assume that $v$ is a Laguerre-Hahn form. Since
$
ad-bc\not\equiv 0,
$
the homographic transformation in \eqref{RST} admits the inverse transformation
\[
S_u=\frac{dS_v-b}{a-cS_v}
=\frac{\widehat a S_v+\widehat b}
       {\widehat c S_v+\widehat d},
\]
where
\[
(\widehat a,\widehat b,\widehat c,\widehat d)
=(d,-b,-c,a).
\]
Moreover,
\[
\widehat a\widehat d-\widehat b\widehat c
=da-(-b)(-c)
=ad-bc
\not\equiv 0.
\]
Therefore, applying the preceding computation to the inverse transformation, with $v$ in place of $u$ and $(d,-b,-c,a)$ in place of $(a,b,c,d)$, shows that the Riccati equation satisfied by $S_v$ is transformed into a Riccati equation for $S_u$. Hence $u$ is a Laguerre-Hahn form. Therefore, the set of Laguerre-Hahn forms is stable under rational spectral transformations.
\end{proof}


As a consequence of the preceding theorem, we recover the stability of semiclassical forms under linear rational spectral transformations, as mentioned in \cite{Zhedanov}, and determine the coefficients of the corresponding first-order linear differential equation.

\begin{corollary}
[Stability of semiclassical forms under linear rational spectral transformations]
\label{cor:semiclassical-stability}
Let $u$ and $v$ be two regular forms in $\mathcal P'$ whose formal Stieltjes functions
satisfy
\begin{equation}
\label{eq:linear-rst}
S(v)(z)=
\frac{a(z)S(u)(z)+b(z)}{d(z)},
\end{equation}
where $a(z)$, $b(z)$ and $d(z)\in\mathcal P$ and $ad\not\equiv0$.

Then $u$ is semiclassical if and only if $v$ is semiclassical.

Moreover, if $u$ satisfies
\begin{equation}
\label{eq:semiclassical-u}
A(z)S'(u)(z)=C(z)S(u)(z)+D(z),
\qquad A\not\equiv0,
\end{equation}
then $v$ satisfies
\begin{equation}
\label{eq:semiclassical-v}
\widetilde A(z)S'(v)(z)=\widetilde C(z)S(v)(z)+\widetilde D(z),
\end{equation}
where
\begin{equation}
\widetilde A =Aad,\quad
\widetilde C=A(a'd-ad')+Cad,\quad
\widetilde D=A(ab'-a'b)-Cab+Da^2.
\end{equation}
\end{corollary}
\begin{proof}
The result follows directly from Theorem~\ref{thm:main} by taking $B=0$ and $c=0$ in \eqref{New-ceff-tilde}.
Indeed, we obtain \(\widetilde B=0,\) and hence $S(v)$ satisfies the first-order linear differential equation \eqref{eq:semiclassical-v}, with $\widetilde A=Aad\not\equiv0$.
Therefore, $v$ is semiclassical whenever $u$ is semiclassical.

Conversely, since $ad\not\equiv0$, the inverse transformation is also linear
\[
S(u)(z)=\frac{d(z)S(v)(z)-b(z)}{a(z)}.
\]
Applying the same argument to this inverse transformation shows that $v$ semiclassical implies $u$ semiclassical. This completes the proof.
\end{proof}

\section{Several Applications}
\label{section4}

In this section, we illustrate the preceding results through several examples of rational spectral transformations. In each case, we explicitly determine the coefficients of the Riccati differential equation satisfied by the transformed Stieltjes function.

\begin{proposition}[Co-recursive form]
\label{prop:co-recursive}
Let $u$ be a Laguerre-Hahn form satisfying \eqref{Riccati-0}, and let $\mu\in\mathbb{C}$. Then the co-recursive form $u^{[\mu]}$ of $u$, defined by
\begin{equation}
S(u^{[\mu]})(z)=\frac{S(u)(z)}{1+\mu S(u)(z)},
\label{co-recursive-RST}
\end{equation}
is also a Laguerre-Hahn form. It satisfies \eqref{Riccati-new} with $S(v)=S(u^{[\mu]})$ and

$$
\widetilde A^{[\mu]} = A,\quad
\widetilde B^{[\mu]} = B-C\mu+D\mu^2,\quad
\widetilde C^{[\mu]} = C-2D\mu,\quad
\widetilde D^{[\mu]} = D.
$$
\end{proposition}
\begin{proof}
The co-recursive form $u^{[\mu]}$ is regular and satisfies $u^{[\mu]}=\mathcal T_{M_\mu}(u)$, where $M_\mu$ is the matrix associated with \eqref{co-recursive-RST} and
$\det M_\mu=1$. Thus, the result follows directly from Theorem~\ref{thm:main}. Finally, taking $a=d=1$, $b=0$ and $c=\mu$ in \eqref{New-ceff-tilde} gives the stated Riccati coefficients.
\end{proof}


\begin{proposition}[$r$-th associated form]
Let $u$ be a Laguerre-Hahn form satisfying \eqref{Riccati-0}. Then, for every $r\geq0$,
the associated form of order $(r+1)$, denoted by $u^{(r+1)}$, is also a
Laguerre-Hahn form and satisfies \eqref{Riccati-new} with
\[
\begin{aligned}
\widetilde A_{r+1}
&=A\gamma_{r+1}
\left(
P_rP_r^{(1)}
-P_{r+1}P_{r-1}^{(1)}
\right)
=A\prod_{\nu=0}^{r}\gamma_{\nu+1},
\\[8pt]
\widetilde B_{r+1}
&=\gamma_{r+1}^2
\Big[
A\big(
P_rP_{r-1}^{(1)\prime}
-P_r'P_{r-1}^{(1)}
\big)
+B\big(P_{r-1}^{(1)}\big)^2
-C P_rP_{r-1}^{(1)}
+D P_r^2
\Big],
\\[8pt]
\widetilde C_{r+1}
&=\gamma_{r+1}
\Big\{
A\Big[
P_{r+1}P_{r-1}^{(1)\prime}
-P_{r+1}'P_{r-1}^{(1)}
+P_r^{(1)\prime}P_r
-P_r^{(1)}P_r'
\Big]
\\
&\qquad
+2B P_r^{(1)}P_{r-1}^{(1)}
-C\big(
P_{r+1}P_{r-1}^{(1)}
+P_r^{(1)}P_r\big)
+2D P_{r+1}P_r
\Big\},
\\[8pt]
\widetilde D_{r+1}
&=A\big(
P_{r+1}P_r^{(1)\prime}
-P_{r+1}'P_r^{(1)}
\big)
+B\big(P_r^{(1)}\big)^2
-C P_{r+1}P_r^{(1)}
+D P_{r+1}^2.
\end{aligned}
\]
\end{proposition}

\begin{proof}
The associated form $u^{(r+1)}$ is regular and satisfies $\displaystyle u^{(r+1)}=\mathcal T_{M^{(r+1)}}(u)$, where $M^{(r+1)}$ is given by \eqref{eq:associated-r-matrix}, with $\displaystyle\det M^{(r+1)}=\prod_{\nu=0}^{r}\gamma_{\nu+1}\neq0$. Thus, the result follows directly from
Theorem~\ref{thm:main}. Finally, taking $a=P_{r+1}$, $b=P_r^{(1)}$, $c=-\gamma_{r+1}P_r$ and
$d=-\gamma_{r+1}P_{r-1}^{(1)}$ in \eqref{New-ceff-tilde} gives the stated Riccati coefficients.
\end{proof}

\begin{proposition}[$r$-perturbed form]
If $u$ is a Laguerre-Hahn form, then the $r$-perturbed form of $u$, denoted by 
$\widetilde{u}:=u\left( \mu_0; _\lambda^\mu ; r\right)$, is also a Laguerre-Hahn form and satisfies \eqref{Riccati-new} with
\[
\begin{aligned}
\widetilde{A} &= A\,(U_rY_r-V_rX_r),\\[6pt]
\widetilde{B} &= A(Y_rX_r'-X_rY_r')+BX_r^2-CX_rY_r+DY_r^2,\\[6pt]
\widetilde{C} &= A(V_rX_r'-V_r'X_r+U_r'Y_r-U_rY_r')+2BU_rX_r-C(U_rX_r+V_rY_r)-2DV_rY_r,\\[6pt]
\widetilde{D} &= A(V_r'U_r-V_rU_r')+BU_r^2-CU_rV_r+DV_r^2,
\end{aligned}
\]
where $\lambda_0:=1,\ \gamma_0:=1$, with transfer polynomials given by \begin{equation}
\label{ET}
\begin{split}
&U_r(z)=\gamma_r\Big\{\widetilde{P}_{r-1}^{(1)}(z){P}_{r-2}^{(1)}(z)-\lambda_r{P}_{r-1}^{(1)}(z)\widetilde{P}_{r-2}^{(1)}(z)\Big\}-\mu_r{P}_{r-1}^{(1)}(z)\widetilde{P}_{r-1}^{(1)}(z),\\
&V_r(z)=\gamma_r\Big\{\widetilde{P}_{r-1}^{(1)}(z){P}_{r-1}(z)-\lambda_r{P}_{r}(z)\widetilde{P}_{r-2}^{(1)}(z)\Big\}-\mu_r{P}_{r}(z)\widetilde{P}_{r-1}^{(1)}(z),\\
&X_r(z)=\gamma_r\Big\{\widetilde{P}_{r}(z){P}_{r-2}^{(1)}(z)-\lambda_r{P}_{r-1}^{(1)}(z)\widetilde{P}_{r-1}(z)\Big\}-\mu_r{P}_{r-1}^{(1)}(z)\widetilde{P}_{r}(z),\\
&Y_r(z)=\gamma_r\Big\{\widetilde{P}_{r}(z){P}_{r-1}(z)-\lambda_r{P}_{r}(z)\widetilde{P}_{r-1}(z)\Big\}-\mu_r{P}_{r}(z)\widetilde{P}_{r}(z),
\end{split}
\end{equation}
\end{proposition}
\begin{proof}
By the recurrence relations \eqref{beta}, the perturbed form $\widetilde u$ is regular. Moreover, 
$\displaystyle\widetilde u=\mathcal T_{M\left( \mu_0; _\lambda^\mu ; r\right)}(u)$, 
where $\displaystyle M\left( \mu_0; _\lambda^\mu ; r\right)$ is the transfer matrix given by \eqref{matrix-pert}. Provided that $\displaystyle\det M\left( \mu_0; _\lambda^\mu ; r\right)=U_rY_r-V_rX_r\not\equiv0$, Theorem~\ref{thm:main} applies and proves the result. Finally, setting $a=-V_r$, $b=-U_r$, $c=Y_r$ and $d=X_r$ in \eqref{New-ceff-tilde} gives the stated Riccati coefficients.
\end{proof}


\begin{proposition}[Christoffel transform] 
Let $u$ be a normalized Laguerre-Hahn form satisfying \eqref{Riccati-0}. Let $p\in\mathcal P$ be a monic polynomial such that the normalized Christoffel transform $v$, defined by
\[
k\,v=p(z)u,
\qquad k:=\langle u,p\rangle\neq0,
\]
is regular. Then $v$ is a Laguerre-Hahn form and satisfies \eqref{Riccati-new} with
\[
\begin{aligned}
\widetilde{A}_C &= A\,p, \quad
\widetilde{B}_C = kB, \quad
\widetilde{C}_C = A\,p' + C\,p - 2B\,(u\theta_0p), \\[4pt]
\widetilde{D}_C &= \frac{1}{k}\Big(A\big(p\,(u\theta_0p)' - p'\,(u\theta_0p)\big) + B\,(u\theta_0p)^2 - C\,p\,(u\theta_0p) + D\,p^2\Big).
\end{aligned}
\]
\end{proposition}
\begin{proof}
The normalized Christoffel form $v$ is regular by hypothesis and satisfies $\displaystyle v=\mathcal T_{M_C}(u)$, where $M_C$ is the transfer matrix given by \eqref{matrix-Christoffel}. Since $\displaystyle \det M_C=kp\not\equiv0$, the Laguerre-Hahn property of $v$ follows from Theorem~\ref{thm:main}. Finally, taking $a=p$, $b=u\theta_0p$, $c=0$ and $d=k$ in \eqref{New-ceff-tilde}, and dividing the resulting Riccati equation by $k$, gives the displayed coefficients.
\end{proof}


\begin{proposition}[Geronimus transform]
Let $u$ be a normalized Laguerre-Hahn form satisfying \eqref{Riccati-0}. Let $q\in\mathcal P$ be a monic
polynomial such that the normalized Geronimus transform $v$, defined by
\[
q(z)v=k\,u,
\qquad k:=\langle v,q\rangle\neq0,
\]
is regular. Then $v$ is a Laguerre-Hahn form and satisfies \eqref{Riccati-new} with
\[
\begin{aligned}
\widetilde A_G&=Aq,\quad
\widetilde B_G=\frac1kBq^2,\quad
\widetilde C_G=Cq-Aq'+2B(v\theta_0q),\\[4pt]
\widetilde D_G&=\frac1kB(v\theta_0q)^2+C(v\theta_0q)
+kD-A(v\theta_0q)'.
\end{aligned}
\]
\end{proposition}
\begin{proof}
The Geronimus relation is represented by $v=\mathcal T_{M_G}(u)$, with $M_G$ is the transfer matrix given by \eqref{matrix-Geronimus} and $\det M_G=kq\not\equiv0$. Whenever $v$ is regular, Theorem~\ref{thm:main} therefore ensures that it is Laguerre-Hahn. Finally, substituting $a=k$, $b=-(v\theta_0q)$, $c=0$ and $d=q$ into \eqref{New-ceff-tilde}, and dividing the resulting equation by $k$, yields the stated Riccati coefficients.
\end{proof}

\begin{proposition}[Inverse form]
\label{cor:inverse}
If $u$ is a Laguerre-Hahn form with $\Delta_n\neq0,~n\geq0$ (assuming that the inverse form is regular), then the inverse form of $u$, denoted by $u^{-1}$, is also a Laguerre-Hahn form and satisfies \eqref{Riccati-new} with

\[
\widetilde A = -A\,z^2, \quad
\widetilde B = D\,z^4, \quad
\widetilde C = C\,z^2+2A\,z, \quad
\widetilde D = B.
\]
\end{proposition}
\begin{proof}
Under the stated regularity condition, the inverse form $u^{-1}$ satisfies $u^{-1}=\mathcal T_{M_{-1}}(u)$, where $M_{-1}$ is the transfer matrix given by \eqref{matrix-inverse}  and $\det M_{-1}=-z^2\not\equiv0$. Hence, Theorem~\ref{thm:main} proves that $u^{-1}$ is Laguerre-Hahn. Finally, choosing $a=d=0$, $b=1$ and $c=z^2$ in \eqref{New-ceff-tilde} gives the announced Riccati coefficients.
\end{proof}

\begin{proposition}\label{prop:adj_delta}
Let $u$ be a Laguerre-Hahn form satisfying \eqref{Riccati-0}. Let $\mu,\beta\in\mathbb C$
be such that the perturbed form $v$, defined by
\[
v=u+\mu\delta_\beta,
\]
is regular. Then $v$ is a Laguerre-Hahn form and satisfies \eqref{Riccati-new} with
\[
\begin{aligned}
& \widetilde A =   A(z-\beta)^2, \quad 
\widetilde B = B(z-\beta)^2, \quad \\[4pt]
& \widetilde C =   C(z-\beta)^2+2B\mu(z-\beta), \quad 
\widetilde D = D(z-\beta)^2+C\mu(z-\beta)+B\mu^2+A\mu.
\end{aligned}
\]
\end{proposition}

\begin{proof}
The form $v$ is regular by assumption and satisfies $v=\mathcal T_{M_\delta}(u)$, where $M_\delta$ is the transfer matrix given by \eqref{matrix-d1}. Its determinant is $(z-\beta)^2\not\equiv0$, so the conclusion follows from Theorem~\ref{thm:main}. Finally, taking $a=d=z-\beta$, $b=-\mu$ and $c=0$ in \eqref{New-ceff-tilde} gives the claimed Riccati coefficients.
\end{proof}


\begin{proposition}\label{prop:adj_Ddelta}

Let $u$ be a Laguerre-Hahn form satisfying \eqref{Riccati-0}. Let $\mu,\beta\in\mathbb C$ be such that the perturbed form $w$, defined by
\[
w=u+\mu\delta_\beta',
\]
is regular. Then $w$ is a Laguerre-Hahn form and satisfies \eqref{Riccati-new} with
\[
\begin{aligned}
\widetilde A &= A(z-\beta)^4, \quad 
\widetilde B = B(z-\beta)^4, \\[4pt]
\widetilde C &= C(z-\beta)^4-2B\mu(z-\beta)^2, \quad 
\widetilde D &= D(z-\beta)^4-C\mu(z-\beta)^2+B\mu^2-2A\mu(z-\beta).
\end{aligned}
\]
\end{proposition}

\begin{proof}
The regular form $w$ is a rational spectral transformation of $u$, namely $w=\mathcal T_{M_{\delta'}}(u)$, with $M_{\delta'}$ is the transfer matrix given by \eqref{matrix-d2}. Since $\det M_{\delta'}=(z-\beta)^4\not\equiv0$, Theorem~\ref{thm:main} applies. Finally, substituting $a=d=(z-\beta)^2$, $b=\mu$ and $c=0$ into \eqref{New-ceff-tilde} yields the stated Riccati coefficients.
\end{proof}

\section{Generalization: composition of rational spectral transformations}
\label{section5}

In this section, we extend the preceding results to successive rational spectral transformations.
We first establish the compatibility of the Riccati coefficient formulas with composition, and then derive a general stability result for Laguerre-Hahn forms under a finite sequence of such transformations.

\begin{lemma}
\label{lem:composition}
Let
\[
M_1=\begin{pmatrix}a_1&b_1\\c_1&d_1\end{pmatrix},
\qquad
M_2=\begin{pmatrix}a_2&b_2\\c_2&d_2\end{pmatrix},
\]
with $a_i,b_i,c_i,d_i\in\mathcal P$ and
\[
\det M_1=a_1d_1-b_1c_1\not\equiv0,
\qquad
\det M_2=a_2d_2-b_2c_2\not\equiv0.
\]
For each matrix
\[
M=\begin{pmatrix}a&b\\c&d\end{pmatrix},
\qquad a,b,c,d\in\mathcal P,
\qquad \det M=ad-bc\not\equiv0,
\]
we define the map
\[
\mathcal R_M:\mathcal P^4\longrightarrow\mathcal P^4,
\qquad
(A,B,C,D)\longmapsto
(\widetilde A,\widetilde B,\widetilde C,\widetilde D),
\]
where
\begin{equation}
\label{eq:T_M}
\begin{aligned}
\widetilde A &= A(ad-bc),\\
\widetilde B &= A(cd'-dc')+Bd^2-Ccd+Dc^2,\\
\widetilde C &= A(a'd-ad'+bc'-b'c)-2Bbd+C(ad+bc)-2Dac,\\
\widetilde D &= A(ab'-a'b)+Bb^2-Cab+Da^2.
\end{aligned}
\end{equation}
Then
\[
\mathcal R_{M_2}\circ\mathcal R_{M_1}=\mathcal R_{M_2M_1}.
\]
Equivalently, for every $(A,B,C,D)\in\mathcal P^4$,
\[
\mathcal R_{M_2}\bigl(\mathcal R_{M_1}(A,B,C,D)\bigr)
=
\mathcal R_{M_2M_1}(A,B,C,D).
\]
\end{lemma}

\begin{proof}
For
\[
M=\begin{pmatrix}a&b\\c&d\end{pmatrix},
\]
let
\[
\Phi_M(X):=\frac{aX+b}{cX+d}.
\]
By construction, $\mathcal R_M$ is the transformation of the coefficients of a Riccati equation induced by the homographic transformation $\Phi_M$.

Let
\[
M_2M_1=
\begin{pmatrix}
\alpha&\beta\\
\gamma&\delta
\end{pmatrix},
\]
where
\[
\alpha=a_2a_1+b_2c_1,\qquad
\beta=a_2b_1+b_2d_1,
\]
\[
\gamma=c_2a_1+d_2c_1,\qquad
\delta=c_2b_1+d_2d_1.
\]
A direct computation gives
\[
\Phi_{M_2}\bigl(\Phi_{M_1}(X)\bigr)
=
\frac{\alpha X+\beta}{\gamma X+\delta}
=
\Phi_{M_2M_1}(X).
\]
Thus,
\[
\Phi_{M_2}\circ\Phi_{M_1}
=
\Phi_{M_2M_1}.
\]

Moreover,
\[
\det(M_2M_1)
=
\det(M_2)\det(M_1)\not\equiv0,
\]
so that the transformation associated with $M_2M_1$ is admissible.

Now let
\[
(A_1,B_1,C_1,D_1)
=
\mathcal R_{M_1}(A,B,C,D)
\]
and
\[
(A_2,B_2,C_2,D_2)
=
\mathcal R_{M_2}(A_1,B_1,C_1,D_1).
\]
Substituting the expressions of $A_1,B_1,C_1,D_1$ from \eqref{eq:T_M} into the second transformation and collecting the coefficients of $A,B,C,D$, one obtains the following identities.

Consequently,
\[
\begin{aligned}
A_2&=A(\alpha\delta-\beta\gamma),\\
B_2&=A(\gamma\delta'-\delta\gamma')
     +B\delta^2-C\gamma\delta+D\gamma^2,\\
C_2&=A(\alpha'\delta-\alpha\delta'
       +\beta\gamma'-\beta'\gamma)
       -2B\beta\delta
       +C(\alpha\delta+\beta\gamma)
       -2D\alpha\gamma,\\
D_2&=A(\alpha\beta'-\alpha'\beta)
     +B\beta^2-C\alpha\beta+D\alpha^2.
\end{aligned}
\]
These are precisely the coefficients obtained from \eqref{eq:T_M} by replacing $(a,b,c,d)$ with $(\alpha,\beta,\gamma,\delta)$. Hence,
\[
(A_2,B_2,C_2,D_2)
=
\mathcal R_{M_2M_1}(A,B,C,D).
\]
Therefore, for every $(A,B,C,D)\in\mathcal P^4$,
\[
\mathcal R_{M_2}
\bigl(\mathcal R_{M_1}(A,B,C,D)\bigr)
=
\mathcal R_{M_2M_1}(A,B,C,D),
\]
and consequently
\[
\mathcal R_{M_2}\circ\mathcal R_{M_1}
=
\mathcal R_{M_2M_1}.
\]
\end{proof}


The preceding lemma allows us to extend the main stability result to successive rational spectral transformations, as stated in the following theorem.

\begin{theorem}[Composition of Rational Spectral Transformations]
\label{thm:composition}
Let $n\geq1$ and let $u_0,u_1,\dots,u_n$ be regular forms in $\mathcal P'$ such that,
for each $i=1,\dots,n$,
\begin{equation}
\label{RST-i}
S(u_i)(z)
=
\frac{a_i(z)S(u_{i-1})(z)+b_i(z)}
{c_i(z)S(u_{i-1})(z)+d_i(z)},
\end{equation}
where
\[
a_i,b_i,c_i,d_i\in\mathcal P,
\qquad
a_id_i-b_ic_i\not\equiv0.
\]
Set
\[
M_i=
\begin{pmatrix}
a_i&b_i\\
c_i&d_i
\end{pmatrix},
\qquad
M=M_nM_{n-1}\cdots M_1
=
\begin{pmatrix}
a&b\\
c&d
\end{pmatrix}.
\]
Then the following assertions hold.

\begin{enumerate}

\item[\textup{(i)}]
$S(u_n)$ is a rational spectral transformation of $S(u_0)$, namely
\begin{equation}
\label{RST-composite}
S(u_n)(z)
=
\frac{a(z)S(u_0)(z)+b(z)}
{c(z)S(u_0)(z)+d(z)},
\end{equation}
and
\begin{equation}
\label{det-composite}
ad-bc
=
\prod_{i=1}^n(a_id_i-b_ic_i)
\not\equiv0.
\end{equation}

\item[\textup{(ii)}]
$u_0$ is a Laguerre-Hahn form if and only if $u_n$ is a Laguerre-Hahn form.

\item[\textup{(iii)}]
Suppose that $S(u_0)$ satisfies
\begin{equation}
\label{Riccati-u0-composition}
A_0S'(u_0)
=
B_0S^2(u_0)
+C_0S(u_0)
+D_0,
\end{equation}
where
\[
A_0,B_0,C_0,D_0\in\mathcal P,
\qquad
A_0\not\equiv0.
\]
For each $i=1,\dots,n$, define recursively
\begin{equation}
\label{recursive-T}
(A_i,B_i,C_i,D_i)
=
\mathcal R_{M_i}
(A_{i-1},B_{i-1},C_{i-1},D_{i-1}).
\end{equation}
Then $S(u_i)$ satisfies
\begin{equation}
\label{Riccati-ui}
A_iS'(u_i)
=
B_iS^2(u_i)
+C_iS(u_i)
+D_i,
\end{equation}
with $A_i\not\equiv0$ for every $i=1,\dots,n$, 
and, moreover,
\begin{equation}
\label{T-composition}
(A_n,B_n,C_n,D_n)
=
\mathcal R_M(A_0,B_0,C_0,D_0).
\end{equation}
In particular, the Riccati equation obtained by applying Theorem~\ref{thm:main} successively to
\[
u_0\longrightarrow u_1\longrightarrow\cdots\longrightarrow u_n
\]
has exactly the same coefficient quadruple as the Riccati equation obtained by applying Theorem~\ref{thm:main} once to the composite transformation $M=M_n\cdots M_1$.

\end{enumerate}
\end{theorem}

\begin{proof}
\textbf{Proof of \textup{(i)}.}

We proceed by induction on $n$. For $n=1$, the assertion is exactly
\eqref{RST-i}.

Suppose that the result holds for $n-1$. We have
\[
S(u_{n-1})
=
\frac{a^{(n-1)}S(u_0)+b^{(n-1)}}
{c^{(n-1)}S(u_0)+d^{(n-1)}},
\]
where
\[
M_{n-1}\cdots M_1
=
\begin{pmatrix}
a^{(n-1)}&b^{(n-1)}\\
c^{(n-1)}&d^{(n-1)}
\end{pmatrix}.
\]
Using \eqref{RST-i} for $i=n$,
\[
S(u_n)
=
\frac{a_nS(u_{n-1})+b_n}
{c_nS(u_{n-1})+d_n}.
\]
Substituting the expression of $S(u_{n-1})$ gives
\[
S(u_n)
=
\frac{
(a_na^{(n-1)}+b_nc^{(n-1)})S(u_0)
+
(a_nb^{(n-1)}+b_nd^{(n-1)})
}{
(c_na^{(n-1)}+d_nc^{(n-1)})S(u_0)
+
(c_nb^{(n-1)}+d_nd^{(n-1)})
}.
\]
By matrix multiplication,
\[
M_n(M_{n-1}\cdots M_1)
=
\begin{pmatrix}
a&b\\
c&d
\end{pmatrix},
\]
and hence
\[
S(u_n)
=
\frac{aS(u_0)+b}{cS(u_0)+d}.
\]
This proves \eqref{RST-composite}.

Furthermore,
\[
ad-bc
=
\det(M)
=
\det(M_n)\cdots\det(M_1)
=
\prod_{i=1}^n(a_id_i-b_ic_i)\not\equiv0.
\]
This proves \eqref{det-composite}.

\medskip
\textbf{Proof of \textup{(ii)}.}

By part \textup{(i)}, the formal Stieltjes functions $S(u_0)$ and $S(u_n)$ are related by the rational spectral transformation
\[
S(u_n)
=
\frac{aS(u_0)+b}{cS(u_0)+d},
\qquad
ad-bc\not\equiv0.
\]
Therefore, Theorem~\ref{thm:main}, applied directly to the pair $(u_0,u_n)$, yields
\[
u_0\text{ is Laguerre-Hahn}
\quad\Longleftrightarrow\quad
u_n\text{ is Laguerre-Hahn}.
\]
This proves \textup{(ii)}.

\medskip
\textbf{Proof of \textup{(iii)}.}

We first prove that each successive transformation gives the Riccati equation \eqref{Riccati-ui}.

For $i=1$, Theorem~\ref{thm:main}, applied to the transformation associated with $M_1$, gives
\[
(A_1,B_1,C_1,D_1)
=
\mathcal R_{M_1}(A_0,B_0,C_0,D_0),
\]
and therefore
\[
A_1S'(u_1)
=
B_1S^2(u_1)+C_1S(u_1)+D_1.
\]
Moreover, by the definition of $\mathcal R_{M_1}$,
\[
A_1=A_0(a_1d_1-b_1c_1)\not\equiv0.
\]

Assume that
\[
A_{i-1}S'(u_{i-1})
=
B_{i-1}S^2(u_{i-1})
+C_{i-1}S(u_{i-1})
+D_{i-1},
\]
with $A_{i-1}\not\equiv0$. Applying Theorem~\ref{thm:main} to the transformation
\[
S(u_i)
=
\frac{a_iS(u_{i-1})+b_i}
{c_iS(u_{i-1})+d_i}
\]
gives
\[
(A_i,B_i,C_i,D_i)
=
\mathcal R_{M_i}
(A_{i-1},B_{i-1},C_{i-1},D_{i-1}),
\]
and hence
\[
A_iS'(u_i)
=
B_iS^2(u_i)
+C_iS(u_i)
+D_i.
\]
Furthermore,
\[
A_i
=
A_{i-1}(a_id_i-b_ic_i)\not\equiv0.
\]
Thus \eqref{Riccati-ui} holds for every $i=1,\dots,n$, and $A_i\not\equiv0$ for every $i$.

It remains to prove \eqref{T-composition}.

By the definition \eqref{recursive-T},
\[
(A_n,B_n,C_n,D_n)
=
\mathcal R_{M_n}
\circ\mathcal R_{M_{n-1}}
\circ\cdots\circ
\mathcal R_{M_1}
(A_0,B_0,C_0,D_0).
\]

By Lemma~\ref{lem:composition},
\[
\mathcal R_{M_n}\circ\mathcal R_{M_{n-1}}
=
\mathcal R_{M_nM_{n-1}}.
\]
More precisely, we prove by induction on $k=1,\dots,n$ that
\[
\mathcal R_{M_k}\circ\mathcal R_{M_{k-1}}\circ\cdots
\circ\mathcal R_{M_1}
=
\mathcal R_{M_kM_{k-1}\cdots M_1}.
\]
For $k=1$ this is trivial. Assuming it holds for $k-1$, we note that
\[
\det(M_{k-1}\cdots M_1)
=
\prod_{j=1}^{k-1}\det(M_j)
\not\equiv0,
\]
so Lemma~\ref{lem:composition} is applicable to the pair $(M_k,M_{k-1}\cdots M_1)$. 
Hence,
\[
\begin{aligned}
\mathcal R_{M_k}\circ
\bigl(\mathcal R_{M_{k-1}}\circ\cdots\circ\mathcal R_{M_1}\bigr)
&=
\mathcal R_{M_k}\circ
\mathcal R_{M_{k-1}\cdots M_1}=
\mathcal R_{M_k(M_{k-1}\cdots M_1)}=
\mathcal R_{M_k\cdots M_1},
\end{aligned}
\]
which proves the claim for $k$. Taking $k=n$ gives
\[
\mathcal R_{M_n}\circ\cdots\circ\mathcal R_{M_1}
=
\mathcal R_{M_n\cdots M_1}.
\]
Since $M=M_n\cdots M_1$, we obtain
\[
(A_n,B_n,C_n,D_n)
=
\mathcal R_M(A_0,B_0,C_0,D_0).
\]
This proves \eqref{T-composition} and completes the proof.
\end{proof}


We further obtain explicit recursive formulas for computing the Riccati coefficients associated with an arbitrary finite sequence of rational spectral transformations.
\begin{proposition}[Explicit coefficients for an $n$-step composition]
\label{cor:n-step}
With the notation of Theorem~\ref{thm:composition} --- in particular,
\[
M_i=
\begin{pmatrix}
a_i&b_i\\
c_i&d_i
\end{pmatrix}
\]
denotes the coefficient matrix of the $i$-th elementary transformation $u_{i-1}\to u_i$, and
\[
M=M_nM_{n-1}\cdots M_1
\]
denotes the full composite matrix --- define the partial composite matrices
\[
M^{\{1\}}:=M_1,\qquad
M^{\{i\}}:=M_iM^{\{i-1\}},
\quad i=2,\dots,n.
\]
Thus, $M^{\{i\}}$ is the coefficient matrix of the composite transformation $u_0\to u_i$, and in particular
\[
M^{\{n\}}=M.
\]
Write
\[
M^{\{i\}}
=
\begin{pmatrix}
a^{\{i\}}&b^{\{i\}}\\
c^{\{i\}}&d^{\{i\}}
\end{pmatrix},
\]
so that
\[
S(u_i)
=
\frac{a^{\{i\}}S(u_0)+b^{\{i\}}}
     {c^{\{i\}}S(u_0)+d^{\{i\}}},
\qquad i=1,\dots,n.
\]

More explicitly, the entries of the partial composite matrices satisfy
\[
\begin{aligned}
a^{\{i\}}
&=a_i a^{\{i-1\}}+b_i c^{\{i-1\}},&
b^{\{i\}}
&=a_i b^{\{i-1\}}+b_i d^{\{i-1\}},\\
c^{\{i\}}
&=c_i a^{\{i-1\}}+d_i c^{\{i-1\}},&
d^{\{i\}}
&=c_i b^{\{i-1\}}+d_i d^{\{i-1\}},
\end{aligned}
\]
for $i=2,\dots,n$, with
\[
(a^{\{1\}},b^{\{1\}},c^{\{1\}},d^{\{1\}})
=(a_1,b_1,c_1,d_1).
\]
Their derivatives are obtained recursively by differentiation of these identities, using the Leibniz rule.

Let
\[
(A,B,C,D):=(A_0,B_0,C_0,D_0),
\]
where $(A_0,B_0,C_0,D_0)$ are the coefficients of \eqref{Riccati-u0-composition}. 
Then the Riccati coefficients $(\widetilde A,\widetilde B,\widetilde C,\widetilde D)$ satisfied by
$S(u_n)$ are obtained by substituting
\[
(a,b,c,d)
:=
(a^{\{n\}},b^{\{n\}},c^{\{n\}},d^{\{n\}})
\]
together with their derivatives into formula~\eqref{New-ceff-tilde} of Theorem~\ref{thm:main}. Explicitly,
\[
\begin{aligned}
\widetilde A
={}&
A\bigl(
a^{\{n\}}d^{\{n\}}
-b^{\{n\}}c^{\{n\}}
\bigr)=
A\prod_{i=1}^n(a_id_i-b_ic_i),
\\[4pt]
\widetilde B
={}&
A\bigl(
c^{\{n\}}d^{\{n\}\prime}
-d^{\{n\}}c^{\{n\}\prime}
\bigr)
+B\bigl(d^{\{n\}}\bigr)^2
-Cc^{\{n\}}d^{\{n\}}
+D\bigl(c^{\{n\}}\bigr)^2,
\\[4pt]
\widetilde C
={}&
A\bigl(
a^{\{n\}\prime}d^{\{n\}}
-a^{\{n\}}d^{\{n\}\prime}
+b^{\{n\}}c^{\{n\}\prime}
-b^{\{n\}\prime}c^{\{n\}}
\bigr)\\
&-2Bb^{\{n\}}d^{\{n\}}
+C\bigl(
a^{\{n\}}d^{\{n\}}
+b^{\{n\}}c^{\{n\}}
\bigr)
-2Da^{\{n\}}c^{\{n\}},
\\[4pt]
\widetilde D
={}&
A\bigl(
a^{\{n\}}b^{\{n\}\prime}
-a^{\{n\}\prime}b^{\{n\}}
\bigr)
+B\bigl(b^{\{n\}}\bigr)^2
-Ca^{\{n\}}b^{\{n\}}
+D\bigl(a^{\{n\}}\bigr)^2.
\end{aligned}
\]

Equivalently, by part~\textup{(iii)} of Theorem~\ref{thm:composition}, $(\widetilde A,\widetilde B,\widetilde C,\widetilde D)$ can be computed recursively by applying formula~\eqref{New-ceff-tilde}
successively to the elementary transformations
\[
u_{i-1}\longrightarrow u_i,
\qquad i=1,\dots,n.
\]

\begin{proof}
By definition,
\[
M^{\{n\}}
=
M_nM_{n-1}\cdots M_1
=
M,
\]
the full composite matrix of Theorem~\ref{thm:composition}. By part~\textup{(i)} of that theorem,
\[
S(u_n)
=
\frac{a^{\{n\}}S(u_0)+b^{\{n\}}}
     {c^{\{n\}}S(u_0)+d^{\{n\}}},
\]
and
\[
\begin{aligned}
a^{\{n\}}d^{\{n\}}
-b^{\{n\}}c^{\{n\}}
&=\det M=\prod_{i=1}^n(a_id_i-b_ic_i)
\not\equiv0.
\end{aligned}
\]
Hence $u_0$ and $u_n$ are related by a single rational spectral transformation of the form \eqref{RST}, with coefficients
\[
(a,b,c,d)
=
(a^{\{n\}},b^{\{n\}},c^{\{n\}},d^{\{n\}}).
\]

Since $S(u_0)$ satisfies the Riccati equation \eqref{Riccati-u0-composition} with
\[
(A,B,C,D)=(A_0,B_0,C_0,D_0),
\]
Theorem~\ref{thm:main}, applied directly to the pair $(u_0,u_n)$, shows that $S(u_n)$ satisfies
\[
\widetilde A\,S'(u_n)
=
\widetilde B\,S^2(u_n)
+\widetilde C\,S(u_n)
+\widetilde D,
\]
where
\[
(\widetilde A,\widetilde B,\widetilde C,\widetilde D)
=
\mathcal R_{M^{\{n\}}}(A,B,C,D).
\]
By formula~\eqref{New-ceff-tilde}, replacing $(a,b,c,d)$ by
\[
(a^{\{n\}},b^{\{n\}},c^{\{n\}},d^{\{n\}})
\]
gives exactly the four formulas displayed above.

In particular,
\[
\widetilde A
=
A\det(M^{\{n\}})
=
A\prod_{i=1}^n(a_id_i-b_ic_i)
\not\equiv0,
\]
since $A=A_0\not\equiv0$, each $a_id_i-b_ic_i\not\equiv0$, and $\mathcal P$ is an integral domain.

Finally, part~\textup{(iii)} of Theorem~\ref{thm:composition} gives directly
\[
(A_n,B_n,C_n,D_n)
=
\mathcal R_M(A_0,B_0,C_0,D_0).
\]
Since $M=M^{\{n\}}$ and $(A,B,C,D)=(A_0,B_0,C_0,D_0)$, it follows that
\[
(A_n,B_n,C_n,D_n)
=
(\widetilde A,\widetilde B,\widetilde C,\widetilde D).
\]
Thus, applying formula~\eqref{New-ceff-tilde} once to the full composite matrix $M^{\{n\}}$, or applying it successively along
\[
u_0\longrightarrow u_1\longrightarrow\cdots\longrightarrow u_n,
\]
yields exactly the same Riccati coefficient quadruple.
\end{proof}
\end{proposition}

\begin{remark}
It is important to distinguish between the two families of coefficients used above:
\begin{itemize}
\item
$a_i,b_i,c_i,d_i$ are the entries of $M_i$, i.e.\ the coefficients of the \emph{single elementary transformation}
\[
u_{i-1}\longrightarrow u_i \,;
\]

\item
$a^{\{i\}},b^{\{i\}},c^{\{i\}},d^{\{i\}}$ are the entries of the \emph{partial composite matrix}
\[
M^{\{i\}}
=
M_iM_{i-1}\cdots M_1,
\]
i.e.\ the coefficients of the \emph{cumulative transformation}
\[
u_0\longrightarrow u_i.
\]
\end{itemize}
These two families coincide only for $i=1$, since $M^{\{1\}}=M_1$; for $i\geq2$, they are in general different polynomials.
\end{remark}

\begin{remark}
By Theorem~\ref{thm:composition}, any finite chain of admissible rational spectral transformations is again a rational spectral transformation. 
In particular, this applies to successive transformations such as perturbations, co-recursive transformations, associated transformations, or any finite combination of them, provided that
each elementary transformation satisfies the hypotheses of
Theorem~\ref{thm:composition}.

Moreover, the final Riccati coefficient quadruple can be obtained either recursively, by applying
\eqref{New-ceff-tilde} at each elementary step, or directly, by a single application of \eqref{New-ceff-tilde} to the composite matrix
\[
M_nM_{n-1}\cdots M_1.
\]
By part~\textup{(iii)} of Theorem~\ref{thm:composition}, the two procedures yield exactly the same coefficient quadruple.
\end{remark}


\section{Algorithm for the symbolic computation of transformed Riccati equations}
\label{section6}

The theoretical results established in the preceding sections provide a general and constructive method for determining the Riccati differential equations associated with rational spectral transformations of Laguerre-Hahn forms, including finite compositions of such transformations. This method is systematized in the following algorithm, which has been implemented in {\it Mathematica$^{\circledR}$}.\\

\subsection{Algorithm RIEQ-RST-LH}

In this algorithm, we adopt the general method provided by Theorem \ref{thm:main} to compute the coefficients of the Riccati equation of the transformed form $v$ using the relations \eqref{New-ceff-tilde} that depend on the transfer matrix of the transformation and the coefficients of the Riccati equation of the original form $u$. 
Propositions \ref{prop:co-recursive}-\ref{prop:adj_Ddelta}, however, provide alternative methods for computing these coefficients, each tailored to a specific transformation. Those propositions also provide the transfer matrices.
In the case of the composition of several transformations, the corresponding transfer matrix is given by the product of the transfer matrices of each transformation according to Theorem \ref{thm:composition}.

Coefficients $\widetilde A(z)$,  $\widetilde B(z)$, $\widetilde C(z)$, and $\widetilde D(z)$, given by the relations \eqref{New-ceff-tilde} in Theorem \ref{thm:main} can have common factors. Thus, it is crucial to simplify them by dividing each one by their greatest common divisor, and to ensure that the director coefficient becomes monic. We will call the resulting coefficients $\widehat A(z)$,  $\widehat B(z)$, $\widehat C(z)$, and $\widehat D(z)$, the reduced coefficients, and the resulting Riccati equation the reduced Riccati equation, according to 
\begin{equation}\label{Red_SE_Riccati_v_0}
\widehat A(z)S'(v_0)(z)=\widehat B(z)S^2(v_0)(z)+\widehat C(z)S(v_0)(z)+\widehat D(z),
\end{equation}
where 
\begin{equation}
\widehat{A}(z)=e(z)\widetilde{A}(z),\ \widehat{B}(z)=e(z)\widetilde{B}(z),\ 
\widehat{C}(z)=e(z)\widetilde{C}(z),\ \widehat{D}(z)=e(z)\widetilde{D}(z),\label{Red_SE}
\end{equation}
with 
\begin{equation}
e(z)=f .  GCD(z),\label{nor_factor}
\end{equation}
where
$GCD(z)$ the greatest common divisor of $\widetilde{A}(z)$, $\widetilde{B}(z)$, $\widetilde{C}(z)$, and $\widetilde{D}(z)$, and $f$ is a constant such that $\widetilde{A}(z)/GCD(z)= f.\widehat{A}(z)$, with $\widehat{A}(z)$ monic. We will call $e(z)$ the normalization factor of the equation \eqref{Riccati-new}.

\vspace{0.5cm}
\noindent \textbf{ALGORITHM RIEQ-RST-LH}
\noindent (\textbf{Riccati Equation} satisfied by the \textbf{Stieltjes Function} of \textbf{Rational Spectral Transformations} of \textbf{Laguerre-Hahn} forms) 
\vspace{0.25cm}

\vspace{0.25cm}
$\bullet$ \textbf{Computation of the TRANSFER MATRIX of the Rational Spectral Transformation}

\vspace{0.25cm}
 \textbf{
$u$ is the original form. $v$ is the transformed form.}

\vspace{0.25cm}
\hspace{0.5cm} $\bullet$ \textbf{ASSOCIATION}: $v=u^{(r)}$, $r\geq 1$.

\vspace{0.15cm}
\hspace{1.5cm} $\bullet$ {\bf Input data}

\hspace{2.0cm} - $r$: order of association, 

\hspace{2.0cm} -  $\beta_{n}$, $\gamma_{n+1}$, $n\geq 0$: recurrence coefficients of $u$. 

\vspace{0.15cm}
\hspace{1.5cm} $\bullet$ {\bf Computations} 

\hspace{2.0cm} - $P_{r-1}(z)$, $P_{r}(z)$: MOP given by \eqref{ic_TTRR}-\eqref{TTRR},

\hspace{2.0cm} - $P_{r-2}^{(1)}(z)$, $P_{r-1}^{(1)}(z)$: associated  of order 1 MOP given by 
\eqref{ic_TTRR_ass}-\eqref{TTRR_ass}, 

\hspace{2.0cm} - $M^{(r)}(z)$: transfer matrix given by \eqref{eq:associated-r-matrix}. 

\vspace{0.25cm}
\hspace{0.5cm} $\bullet$ \textbf{PERTURBATION}: 
$v=u\left(\mu_0;\,{\mu_1,...,\mu_r\atop\lambda_1,...\lambda_r}\,;r\right)$, $r\geq 0$.

\hspace{1.5cm} $\bullet$ {\bf Input data}

\hspace{2.0cm} - $r$: order of perturbation, 

\hspace{2.0cm} - $\mu_0$,..., $\mu_r$; $\lambda_1$,..., $\lambda_r$: parameters of perturbation,

\hspace{2.0cm} -  $\beta_{n}$, $\gamma_{n+1}$, $n\geq 0$: recurrence coefficients of $u$. 

\vspace{0.15cm}
\hspace{1.5cm} $\bullet$ {\bf Computations} 

\hspace{2.0cm} - $P_{r-1}(z)$, $P_{r}(z)$: MOP given by \eqref{ic_TTRR}-\eqref{TTRR},

\hspace{2.0cm} - $\widetilde{P}_{r-1}(z)$, $\widetilde{P}_{r}(z)$: perturbed MOP given by \eqref{ic_TTRR_corec} and
\eqref{TTRR_corec} for $r=0$,

\hspace{2.3cm} and by \eqref{ic_TTRR_per}, 
\eqref{TTRR_per}, and \eqref{beta} for $r>0$,

\hspace{2.0cm} - $P_{r-2}^{(1)}(z)$, $P_{r-1}^{(1)}(z)$:  associated of order 1 MOP given by \eqref{ic_TTRR_ass}-\eqref{TTRR_ass}, and \eqref{RCO_ass}. 

\hspace{2.0cm} - $\widetilde{P}_{r-2}^{(1)}(z)$, $\widetilde{P}_{r-1}^{(1)}(z)$: associated of order 1 of perturbed MOP, 

\hspace{2.0cm} - $U_r(z)$, $V_r(z)$, $X_r(z)$, $Y_r(z)$: transfer polynomials given by \eqref{prelim:ET}.

\hspace{2.0cm} - $M\left(\mu_0;\,{\mu_1,...,\mu_r\atop\lambda_1,...,\lambda_r}\,;r\right)(z)$: transfer matrix given by \eqref{matrix-pert}.

\vspace{0.25cm}
\hspace{0.5cm} $\bullet$ \textbf{INVERSE}: $v=u^{-1}$.

\vspace{0.15cm}
\hspace{1.5cm} $\bullet$ {\bf Computations} 

\hspace{2.0cm} - $M_{-1}(z)$: transfer matrix given by \eqref{matrix-inverse}.

\vspace{0.25cm}
\hspace{0.5cm} $\bullet$ \textbf{CHRISTOFFEL transformation}: $kv=p(z)u$.

\hspace{1.5cm} $\bullet$ {\bf Input data}: 

\hspace{2.0cm} -  $p(z)$: polynomial, 

\hspace{2.0cm}  - $(u)_n$, $n\geq 0$: moments of $u$. 

\vspace{0.15cm}
\hspace{1.5cm} $\bullet$ {\bf Computations} 

\hspace{2.0cm} - $k$: normalization factor given by $k=\langle u,p\rangle$,

\hspace{2.0cm} - $u\theta_0 p$: given by  \eqref{thetac} and \eqref{rpd},

\hspace{2.0cm} - $M_C(z)$: transfer matrix given by \eqref{matrix-Christoffel}.

\vspace{0.25cm}
\hspace{0.5cm} $\bullet$ \textbf{GERONIMUS transformation}: $q(z)v=ku$

\hspace{1.5cm} $\bullet$ {\bf Input data} 

\hspace{2.0cm} -  $q(z)$: polynomial, 

\hspace{2.0cm}  - $(v)_n$, $n\geq 0$: moments of $v$. 

\vspace{0.15cm}
\hspace{1.5cm} $\bullet$ {\bf Computations} 

\hspace{2.0cm} - $k$: normalization factor given by $k=\langle v,p\rangle$,

\hspace{2.0cm} - $v\theta_0 q$: given by \eqref{thetac} and \eqref{rpd},

\hspace{2.0cm} - $M_G(z)$: transfer matrix given by \eqref{matrix-Geronimus}.

\vspace{0.25cm}
\hspace{0.5cm} $\bullet$ \textbf{ADJUNCTION of a DIRAC MASS}: $v=u+\mu \delta_{\beta}$

\hspace{1.5cm} $\bullet$ {\bf Input data} 

\hspace{2.0cm} -  $\mu$: weight,

\hspace{2.0cm} -  $\beta$: point.

\vspace{0.15cm}
\hspace{1.5cm} $\bullet$ {\bf Computations} 

\hspace{2.0cm} -  $M_{\mu\delta_\beta}(z)$: transfer matrix given  by \eqref{matrix-d1}.

\vspace{0.25cm}
\hspace{0.5cm} $\bullet$ \textbf{ADJUNCTION of the DERIVATIVE of a DIRAC MASS}: 
$v=u+\mu \delta'_{\beta}$

\hspace{1.5cm} $\bullet$ {\bf Input data}: 

\hspace{2.0cm} -  $\mu$: weight,

\hspace{2.0cm} -  $\beta$: point.

\vspace{0.15cm}
\hspace{1.5cm} $\bullet$ {\bf Computations} 

\hspace{2.0cm} - $M_{\mu\delta_\beta'}(z)$: transfer matrix given by \eqref{matrix-d2}.

\vspace{0.25cm}

\vspace{0.25cm}
$\bullet$  {\bf COMPUTATION of the COEFFICIENTS of the Riccati equation satisfied by $S(v)(z)$}: 

\vspace{0.15cm}
\hspace{0.5cm} $\bullet$ {\bf Input data}: 

\hspace{1.0cm} - $A(z)$, $B(z)$, $C(z)$, and $D(z)$: coefficients of the Riccati equation of $S(u)(z)$,

\hspace{1.0cm} - $M(z)$: any of the preceding transfer matrices.

\vspace{0.15cm}
\hspace{0.5cm} $\bullet$  {\bf Computations}: 
\vspace{0.1cm}

\hspace{1.0cm} - $\widetilde{A}(z)$, $\widetilde{B}(z)$, $\widetilde{C}(z)$, $\widetilde{D}(z)$:  coefficients of the Riccati equation of $S(v)(z)$ given by \eqref{New-ceff-tilde}. 

\hspace{1.0cm} - $GCD(z)$: greatest common divisor of $\widetilde{A}(z)$, $\widetilde{B}(z)$, $\widetilde{C}(z)$, and $\widetilde{D}(z)$.

\hspace{1.0cm} - $e(z)$: normalization factor given by \eqref{nor_factor}, 

\hspace{1.0cm} - $\widehat{A}(z)$, $\widehat{B}(z)$, $\widehat{C}(z)$, $\widehat{D}(z)$: reduced coefficients
of the Riccati equation of $S(v)(z)$ given by 

\hspace{1.2cm}
\eqref{Red_SE_Riccati_v_0}-\eqref{Red_SE}.

\vspace{0.25cm}
$\bullet$ {\bf RESULTS}:
\vspace{0.1cm}

- $M(z)$: transfer matrix,

\vspace{0.1cm}

- $e(z)$: normalization factor,

\vspace{0.1cm}

- $\widehat{A}(z)$, $\widehat{B}(z)$, $\widehat{C}(z)$, $\widehat{D}(z)$: reduced coefficients of the Riccati equation of $S(v)(z)$.

\vspace{0.5cm}
$\bullet$  {\bf COMPOSITION OF $N$ Spectral Rational Transformations}: 

\vspace{0.15cm}
\hspace{0.5cm} $\bullet$  {\bf Initial computations}
\vspace{0.1cm}

\hspace{1.0cm} - $M_1(z)$, ..., $M_N(z)$: transfer matrices of each transformation, 

\hspace{1.0cm} - $M(z)=M_N(z). \ldots .M_1(z)$:  product of the transfer matrices.

\vspace{0.15cm}
\hspace{0.5cm} $\bullet$ {\bf Input data}:

\hspace{1.0cm} - $M(z)$: transfer matrix of the composition,

\hspace{1.0cm} - $A(z)$, $B(z)$, $C(z)$, and $D(z)$: coefficients of the Riccati equation of $S(u)(z)$.
 
 \vspace{0.15cm}
\hspace{0.5cm} $\bullet$  {\bf Computations}
\vspace{0.1cm}

\hspace{1.0cm} - $e(z)$: normalization factor,

\vspace{0.1cm}

\hspace{1.0cm} - $\widehat{A}(z)$, $\widehat{B}(z)$, $\widehat{C}(z)$, $\widehat{D}(z)$: reduced coefficients of the Riccati equation of $S(v)(z)$ given by 

\hspace{1.2cm} \eqref{New-ceff-tilde}, and \eqref{Red_SE_Riccati_v_0}-\eqref{Red_SE}. 

\vspace{0.25cm}
\noindent $\bullet$ {\bf PRESENTATION of RESULTS}
\vspace{0.15cm}

Results are expressed in the canonical basis $\{z^n\}_{n\geq 0}$, with factorization carried out, whenever possible, with respect to degree $n$ and the parameters of the form.


\section{Symbolic results}
\label{section7}

To illustrate the proposed algorithmic approach, we apply it to several rational spectral transformations as well as their compositions of the classical Bessel form \cite{Maroni-1994} and of the Laguerre-Hahn form of class zero analogous to Bessel Case 1 \cite{Article3,Article2}. 
We recall that the associated, perturbed, and inverse of a semiclassical form lead to Laguerre–Hahn forms, whereas the Christoffel and Geronimus transformations, together with the adjunction of Dirac masses and their derivatives, preserve the semiclassical character.

For each transformation, we explicitly determine the transfer matrix, the normalization factor \eqref{nor_factor}, and the reduced coefficients of the Riccati equation satisfied by the Stieltjes function of the transformed form given in \eqref{Red_SE_Riccati_v_0}-\eqref{Red_SE}.
All computations are performed using the RIEQ-RST-LH algorithm, implemented in {\it Mathematica$^{\circledR}$}, with parameters treated symbolically. The resulting expressions demonstrate the applicability and effectiveness of the proposed method.


We begin by recalling the regularity conditions,  moments, recurrence coefficients, and coefficients of the Riccati equation of the classical Bessel form ${\cal B}(\alpha)$ \cite{Maroni-1994}, which constitute the input data of the algorithm.

\vspace{0.25cm}
\noindent \textbf{Regularity conditions}
$$\alpha\neq \frac{n}{2},\quad n\geq 0.$$
\vspace{0.25cm}
\noindent \textbf{Moments}

\begin{equation}\label{MOM_Bessel}
\left({\cal B}(\alpha)\right)_{n}=(-1)^n2^n\frac{\Gamma(2\alpha)}{\Gamma(n+2\alpha)},\quad n\geq 0.
\end{equation}

\vspace{0.25cm}
\noindent \textbf{Recurrence coefficients}
\begin{equation}\label{RCO_Bessel}
\beta_{0}=-\frac{1}{\alpha}, \ \beta_{n+1}=\frac{1-\alpha}{(n+\alpha)(n+\alpha+1)};\
\gamma_{n+1}=-\frac{(n+1)(n+2\alpha-1)}{(2n+2\alpha-1)(n+\alpha)^2(2n+2\alpha+1)},\ n\geq 0.
\end{equation}

\vspace{0.25cm}
\noindent \textbf{Coefficients of the Riccati equation}
\begin{equation}\label{SE_Bessel}
A(z)=z^2\quad, \quad B(z)=0 \quad, \quad C(z)=2(\alpha-1)z+2\quad, \quad D(z)=2\alpha-1.
\end{equation}

The Laguerre-Hahn form of class 0 analogous to Bessel Case 1 \cite{Article2} is related to 
${\cal B}(\alpha)$ through the following equality:
\begin{equation}\label{CLBesselLH0}
{\cal B}(\tau,\lambda,\rho;\alpha) ={\cal B}^{(\tau)}(\alpha)\left(\lambda;\,{0\atop\rho}\,;1\right),
\end{equation}
which means that ${\cal B}(\tau,\lambda,\rho;\alpha)$ is an incomplete perturbation of order 1, with parameters $\lambda$ and $\rho$,
of the associated of order $\tau$ of ${\cal B}(\alpha)$.
The regularity conditions,  moments,  recurrence coefficients, and  coefficients of the Riccati equation of ${\cal B}(\tau,\lambda,\rho;\alpha)$, which constitute the input data for the algorithm, are given below:

\vspace{0.25cm}
\noindent \textbf{Regularity conditions} \cite{Article2}
\[
\tau,\  \lambda,\ \rho,\ \alpha \in \mathbb{C}, \quad
\rho \neq 0, \quad \tau+1 \neq -n, \quad \tau+2\alpha-1 \neq -n, \quad \tau+\alpha \neq -n/2, \quad n\geq 0.
\]

\noindent \textbf{First moments} \cite{Article3}
\begin{align}
&(u)_0 = 1,\quad (u)_1 = \frac{1-\alpha}{(\tau+\alpha)(\tau+\alpha-1)} + \lambda, \label{MOM_LHBessel1_01}\\[2mm] 
&(u)_2 = \left(\frac{1-\alpha}{(\tau+\alpha)(\tau+\alpha-1)} + \lambda \right)^2 - \rho\frac{(\tau+1)(\tau+2\alpha-1)}{(2\tau+2\alpha-1)(\tau+\alpha)^2(2\tau+2\alpha+1)}. \label{MOM_LHBessel1_2}
\end{align}

\noindent \textbf{Recurrence coefficients} \cite{Article2}
\begin{align*}
&\beta_0 = \frac{1-\alpha}{(\tau+\alpha)(\tau+\alpha-1)} + \lambda,\quad
\beta_{n+1} = \frac{1-\alpha}{(n+\tau+\alpha)(n+\tau+\alpha+1)}, \quad n\geq 0, \\
&\gamma_1 = -\rho\frac{(\tau+1)(\tau+2\alpha-1)}{(2\tau+2\alpha-1)(\tau+\alpha)^2(2\tau+2\alpha+1)},\\
&\gamma_{n+1} = \frac{(n+\tau+1)(n+\tau+2\alpha-1)}{(2n+2\tau+2\alpha-1)(n+\tau+\alpha)^2(2n+2\tau+2\alpha+1)}, \quad n\geq 1.
\end{align*}

\vspace{0.25cm}
\noindent \textbf{Coefficients of the Riccati equation}  \cite{Article2}
\begin{eqnarray}
A(z)&=&z^2, \label{SE_LH0_Bessel_A}\\
B(z)&=&\frac{1-\rho}{\rho}\left(2(\tau+\alpha)-1\right)z^2+2\left(\frac{1-\alpha}{\tau+\alpha}+\beta_0\left((\tau+\alpha)\frac{\rho-2}{\rho}+\frac{1}{\rho}\right)\right)z+\\
&& \left(\frac{2\tau+2\alpha-1}{\rho}\right)\beta_0^2 + 2\frac{\alpha-1}{\tau+\alpha}\beta_0 - \frac{\rho(\tau+1)(\tau+2\alpha-1)}{\left(2(\tau+\alpha)-1\right)(\tau+\alpha)^2}.\label{SE_LH0_Bessel_B}\\
C(z) &=&2\left((\tau+\alpha)\left(\frac{2}{\rho}-1\right) - \frac{1}{\rho}\right)z - \frac{2}{\rho}\big(2(\tau+\alpha)-1\big)\beta_0 - 2\frac{\alpha-1}{\tau+\alpha},\label{SE_LH0_Bessel_C}\\
D(z) &=& \frac{1}{\rho}(2\tau+2\alpha-1). \label{SE_LH0_Bessel_D}
\end{eqnarray}

In the remainder of this section, we present the results obtained for each transformation.

\vspace{0.5cm}
\noindent\textbf{ASSOCIATION}
\vspace{0.25cm}

Next, we present the results for $v={\cal B}^{(\tau)}(\alpha)$, and $\tau=1,2,3$. This is a particular case of \eqref{CLBesselLH0} corresponding to $\lambda=0$ and $\rho=1$.
The input data is constituted by the recurrence coefficients and the coefficients of the Riccati equation of 
${\cal B}(\alpha)$ given in \eqref{RCO_Bessel} and \eqref{SE_Bessel}, respectively.

\vspace{0.25cm}
$\bullet$ $\tau=1$, $v={\cal B}^{(1)}(\alpha)$
\begin{eqnarray}
&& M^{(1)}=\left(
\begin{array}{ll}
z+ \frac{1}{\alpha } & 1 \\
 \frac{1}{\alpha ^2 (2 \alpha +1)} & 0 \\
\end{array}
\right);\quad e(z)=-\frac{1}{\alpha ^2 (2 \alpha +1)};\label{M_1_ass_Bessel}\\
&& \widehat A^{(1)}(z)=z^2,\  \widehat B^{(1)}(z)=-\frac{2 \alpha -1}{\alpha ^2 (2 \alpha +1)},\
 \widehat C^{(1)}(z)=2 \alpha  z+\frac{2
   (\alpha -1)}{\alpha }+,\ \widehat D^{(1)}(z)=2 \alpha +1.\label{SE_1_ass_Bessel}
\end{eqnarray}

\vspace{0.25cm}
$\bullet$ $\tau=2$, $v={\cal B}^{(2)}(\alpha)$
\begin{eqnarray}
&&M^{(2)}=\left(
\begin{array}{ll}
z^2+\frac{2 z}{\alpha +1}+ \frac{2}{(\alpha +1) (2 \alpha +1)}
   & z+\frac{\alpha -1}{\alpha  (\alpha +1)} \\
 \frac{4 (\alpha  z+1)}{(\alpha +1)^2 (2 \alpha +1) (2 \alpha +3)}&
   \frac{4 \alpha }{(\alpha +1)^2 (2 \alpha +1) (2 \alpha +3)}\\
\end{array}
\right);\label{M_2_ass_Bessel}\\
&& e(z)=\frac{4 z^2}{\alpha  (\alpha +1)^2 (2 \alpha +1)^2 (2 \alpha
   +3)};\notag\\
 && \widehat A^{(2)}(z)=z^2,\  \widehat B^{(2)}(z)=-\frac{4 \alpha }{(\alpha +1)^2 (2 \alpha
   +3)},\ 
 \widehat C^{(2)}(z)=2 (\alpha +1) z+\frac{2 (\alpha -1)}{\alpha +1},\label{SE_2_ass_Bessel_A_B_C}\\
 && \widehat D^{(2)}(z)=2
   \alpha +3. \label{SE_2_ass_Bessel_D}
\end{eqnarray}

\vspace{0.25cm}
$\bullet$ $\tau=3$, $v={\cal B}^{(3)}(\alpha)$
\begin{eqnarray}
&&a^{(3)}= z^3+\frac{3z^2}{\alpha +2}+\frac{6 z}{(\alpha +2) (2 \alpha +3)}+\frac{2}{(\alpha +1) (\alpha +2) (2 \alpha +3)},\label{M_3_ass_Bessel_a}\\ 
&&b^{(3)}=   z^2+\frac{2 (\alpha -1) z}{\alpha 
   (\alpha +2)}+ \frac{4 \alpha ^2-4 \alpha +3}{\alpha  (\alpha +2) (2 \alpha
   +1) (2 \alpha +3)}, \label{M_3_ass_Bessel_b}\\
&&c^{(3)}=   
 \frac{3 }{(\alpha +2)^2 (2 \alpha +3)
   (2 \alpha +5)}\left((2 \alpha +1) z^2+\frac{2(2 \alpha +1) z}{(\alpha +1)} +\frac{2}{(\alpha +1)}\right),\label{M_3_ass_Bessel_c}\\ 
&&d^{(3)}=     \frac{3 (2 \alpha +1) }{(\alpha +2)^2 (2
   \alpha +3) (2 \alpha +5)}\left(z+\frac{(\alpha -1) }{\alpha  (\alpha +1) } \right);\label{M_3_ass_Bessel_d}\\
&& e(z)=-\frac{12 }{\alpha  (\alpha +1)^2 (\alpha +2)^2 (2 \alpha
   +1) (2 \alpha +3)^2 (2 \alpha +5)};\notag\\
&& \widehat A^{(3)}(z)=z^2,\  \widehat B^{(3)}(z)=-\frac{3 (2 \alpha +1)}{(\alpha +2)^2 (2 \alpha
   +5)},\  \widehat C^{(3)}(z)=2 (\alpha +2) z+\frac{2 (\alpha -1)}{\alpha +2},\label{SE_3_ass_Bessel_A_B_C}\\
   && \widehat D^{(3)}(z)=2
   \alpha +5.\label{SE_3_ass_Bessel_D}
\end{eqnarray}

It can be verified that the coefficients of the Riccati equation obtained coincide with those given in  \eqref{SE_LH0_Bessel_A}-\eqref{SE_LH0_Bessel_D} for the values of parameters $\lambda=0$ and $\rho=1$.
 
\vspace{0.25cm}

Now, we consider the composition of the association of order 2 with the association of order 1 of ${\cal B}(\alpha)$, and vice versa.
\vspace{0.25cm}

\vspace{0.25cm}
\noindent $\bullet$ First transformation: $v={\cal B}^{(1)}$

\vspace{0.15cm}
The transfer matrix is given in \eqref{M_1_ass_Bessel}, and the coefficients of the Riccati equation of $S(v)(z)$ are given in \eqref{SE_1_ass_Bessel}. 

\vspace{0.25cm}
\noindent $\bullet$ Second transformation: $w=v^{(2)}$

\vspace{0.15cm}
The input data for the computation of the transfer matrix are the recurrence coefficients of $v$:
$$\beta^{(1)}_{n}=\beta_{n+1}, \quad \gamma^{(1)}_{n+1}=\gamma_{n+2},\quad n\geq 0,$$
with $\beta_{n+1}$ and $\gamma_{n+2}$ given by \eqref{SE_Bessel}.
The resulting transfer matrix is
$$(M^{(1)})^{(2)}(z)=\left(
\begin{array}{ll}
 z^2+\frac{2 (\alpha -1) z}{\alpha 
   (\alpha +2)}+\frac{4 \alpha ^2-4 \alpha +3}{\alpha  (\alpha +2) (2 \alpha
   +1) (2 \alpha +3)} & z+\frac{\alpha -1}{(\alpha +1) (\alpha +2)}
   \\
\frac{3 (2\alpha +1)}{(\alpha +2)^2 (2 \alpha +3) (2 \alpha +5)}\left(z+\frac{(\alpha -1)}{\alpha  (\alpha +1)} \right) &
   \frac{3 (2 \alpha +1)}{(\alpha +2)^2 (2 \alpha +3) (2
   \alpha +5)} \\
\end{array}
\right).$$
The input data for the computation of the Riccati equation satisfied by $S(w)(z)$ are the preceding matrix and the coefficients of the Riccati equation \eqref{SE_1_ass_Bessel}.
The result coincides with \eqref{SE_3_ass_Bessel_A_B_C}-\eqref{SE_3_ass_Bessel_D}.
Moreover, the transfer matrix of the composition of the two associations is given by the following product of the two transfer matrices: $(M^{(1)})^{(2)}(z).M^{(1)}(z)$.
The result coincides with the transfer matrix, $M^{(3)}(z)$, of ${\cal B}_0^{(3)}$, given in
\eqref{M_3_ass_Bessel_a}-\eqref{M_3_ass_Bessel_d}.

\vspace{0.25cm}
Equivalently, we can start with the association of order 2 and then do the association of order 1. 

\vspace{0.25cm}
\noindent $\bullet$ First transformation: $v={\cal B}^{(2)}$

\vspace{0.15cm}
The transfer matrix is given in \eqref{M_2_ass_Bessel}, and the coefficients of the Riccati equation of $S(v)(z)$ are given in \eqref{SE_2_ass_Bessel_A_B_C}-\eqref{SE_2_ass_Bessel_D}. 

\vspace{0.25cm}
\noindent $\bullet$ Second transformation: $w=v^{(1)}$

The input data for the computation of the transfer matrix are the recurrence coefficients of $v$:
$$\beta^{(2)}_{n}=\beta_{n+2}, \quad \gamma^{(2)}_{n+1}=\gamma_{n+3},\quad n\geq 0,$$
with $\beta_{n+2}$ and $\gamma_{n+3}$ given by \eqref{SE_Bessel}.
The resulting transfer matrix is
$$(M^{(2)})^{(1)}(z)=
\left(
\begin{array}{ll}
z+ \frac{\alpha -1}{(\alpha +1) (\alpha +2)} & 1 \\
 \frac{3 (2 \alpha +1)}{(\alpha +2)^2 (2 \alpha +3) (2 \alpha
   +5)} & 0 \\
\end{array}
\right).$$
The input data for the computation of the Riccati equation satisfied by $S(w)(z)$ are the preceding matrix and the coefficients of the Riccati equation \eqref{SE_2_ass_Bessel_A_B_C}-\eqref{SE_2_ass_Bessel_D}.
The result coincides with \eqref{SE_3_ass_Bessel_A_B_C}-\eqref{SE_3_ass_Bessel_D}.
Moreover, the transfer matrix of the composition of the two associations is given by the following product of the two transfer matrices, $(M^{(2)})^{(1)}(z).M^{(2)}(z)$, which coincides with $M^{(3)}(z)$.

\vspace{0.5cm}
\noindent\textbf{PERTURBATION}
\vspace{0.25cm}

Next, we present the results for several perturbations of $u={\cal B}(\alpha)$. The input data is constituted by the recurrence coefficients and the coefficients of the Riccati equation of 
${\cal B}(\alpha)$ given in \eqref{RCO_Bessel} and \eqref{SE_Bessel}, respectively.

\vspace{0.25cm}
\noindent $\bullet$ Co-recursive case: $v={\cal B}(\alpha)\left(\lambda;0\right)$.
\vspace{0.25cm}
\begin{eqnarray}
&&M(z)=\left(
\begin{array}{cc}
 1 & 0 \\
 \lambda  & 1 \\
\end{array}
\right);\quad e(z)=1;\notag\\
&&
\widehat A(z)=z^2,\  \widehat B(z)=-2 (\alpha
   -1) \lambda  z+\lambda  (2 \alpha  \lambda -\lambda -2),\notag\\
&&
  \widehat C(z)=2 (\alpha -1) z-2 (2 \alpha  \lambda
   -\lambda -1),\ \widehat D(z)=2 \alpha -1.\notag
\end{eqnarray}

\vspace{0.25cm}
\noindent $\bullet$ Incomplete perturbation of order 1:
$v={\cal B}(\alpha)\left(\lambda;\,{0\atop\rho}\,;1\right)$, $\rho\neq 0$.
\vspace{0.25cm}
\begin{eqnarray}
M(z)& =& \left(
\begin{array}{cc}
 \frac{1}{\alpha ^2 (2 \alpha +1)} & 0 \\
 \frac{(\rho -1) z}{\alpha ^2 (2 \alpha +1)}+\frac{\alpha  \lambda +\rho -1}{\alpha ^3 (2 \alpha
   +1)} &
   \frac{\rho }{\alpha ^2 (2 \alpha +1)} \\
\end{array}
\right);\quad e(z)=\frac{\rho }{\alpha ^4 (2 \alpha +1)^2};\notag\\
\widehat A(z)& =&z^2,\notag\\
  \widehat B(z)& =&-\frac{(2 \alpha -1) (\rho -1) z^2}{\rho }+\frac{2
   z \left(\alpha ^2 \lambda  (\rho -2)+\alpha  (\lambda -2 \rho
   +2)+\rho -1\right)}{\alpha  \rho }\notag\\
   &&+\frac{\left(2 \alpha ^2 \lambda +\alpha  (-\lambda -2)-\rho +1\right) (\alpha  \lambda +\rho -1)}{\alpha
   ^2 \rho },\notag\\
\widehat C(z)& =&-\frac{2 z (\alpha  (\rho -2)+1)}{\rho }-\frac{2 \left(2 \alpha ^2 \lambda +\alpha  (-\lambda +\rho -2)-\rho
   +1\right)}{\alpha  \rho },\quad 
 \widehat D(z) = \frac{2 \alpha -1}{\rho }.\notag
\end{eqnarray}

\vspace{0.25cm}
\noindent $\bullet$ Perturbation of order 1: $v={\cal B}(\alpha)\left(\lambda_0;\,{\lambda_1\atop\rho_1}\,;1\right)$, $\rho_1\neq 0$.
\vspace{0.25cm}
\begin{eqnarray}
a(z) & = &
\lambda _1 z+ \frac{2 \alpha ^2 \lambda _1+\alpha  \lambda _1+1}{\alpha ^2
   (2 \alpha +1)},\quad
b(z)= \lambda _1, \notag\\
c(z)& = & -\lambda _1z^2+\frac{z \left(2 \alpha ^3 \lambda _0 \lambda _1
+\alpha^2 (\lambda _0 \lambda _1-4  \lambda _1)-2 \alpha 
   \lambda _1+\rho _1-1\right)}{\alpha ^2 (2 \alpha +1)}\notag\\
   &&+\frac{2 \alpha ^3 \lambda _0 \lambda _1+
   \alpha ^2( \lambda _0\lambda _1-2  \lambda _1)+\alpha  \lambda _0-\alpha
    \lambda _1+\rho _1-1}{\alpha ^3 (2 \alpha +1)}, \notag\\
d(z) & = &-\lambda _1 z+ \frac{2 \alpha ^3 \lambda _0 \lambda _1
+\alpha ^2( \lambda_0 \lambda _1-2\lambda _1)-\alpha  \lambda
   _1+\rho _1}{\alpha ^2 (2 \alpha +1)}; 
\notag\\
e(z)& = &\frac{\rho _1}{\alpha ^4 (2 \alpha +1)^2};\notag\\
\widehat A (z)& = & z^2,\notag\\  
 \widehat B(z)& = &\frac{2 (2 \alpha +1)
   \alpha ^3 \lambda _1 z^3}{\rho _1} -\frac{z^2}{\rho _1}\left(4 \alpha ^4 \lambda _1 \left(2 \lambda _0+\lambda
   _1\right)+4 \alpha ^3 \lambda _1 \left(\lambda
   _0+\lambda _1-3\right)\right.\notag\\
   &&\hspace{4.2cm}\left.+\alpha ^2 \left(\lambda
   _1-2\right) \lambda _1+2 \alpha  \left(\lambda
   _1+\rho _1-1\right)-\rho _1+1\right) \notag\\
   &&+\frac{2 z}{\alpha  \rho _1} \left(2 \alpha ^5 \lambda _0 \lambda _1 \left(\lambda _0+2
   \lambda _1\right)+\alpha ^4 \lambda _1 \left(\lambda
   _0^2+4 \lambda _1 \lambda _0-8 \lambda _0-4 \lambda
   _1\right)\right.\notag\\
   &&\hspace{1.2cm}\left.+\alpha ^3 \lambda _1 \left(\lambda _0
   \lambda _1-4 \lambda _1+6\right)+\alpha ^2 \left(2
   \lambda _1 \rho _1+\lambda _0 \rho _1-\lambda _1^2+2
   \lambda _0 \lambda _1-\lambda _1-2 \lambda
   _0\right)\right.\notag\\
   &&\hspace{1.2cm}\left.+\alpha  \left(\lambda _1 \rho _1+\lambda
   _0-2 \lambda _1-2 \rho _1+2\right)+\rho _1-1\right),\notag\\    
&&  -\frac{1}{\alpha ^2 \rho _1}\left(2 \alpha ^3 \lambda _0 \lambda _1+\alpha ^2
   \left(\lambda _0-2\right) \lambda _1+\alpha 
   \left(\lambda _0-\lambda _1\right)+\rho _1-1\right)\notag\\
   && \hspace{1.3cm}\left(2 \alpha ^3 \lambda _0 \lambda _1+\alpha ^2
   \left(\lambda _1 \lambda _0-2 \lambda _0-2 \lambda
   _1\right)+\alpha  \left(\lambda _0-\lambda
   _1+2\right)+\rho _1-1\right),\notag\\
 \widehat C(z)& = &\frac{4 (2 \alpha +1) \alpha
   ^3 \lambda _1 z^2}{\rho _1}\notag\\
   &&-\frac{2 z \left(4 \alpha ^4 \lambda _1 \left(\lambda _0+\lambda
   _1\right)+2 \alpha ^3 \lambda _1 \left(\lambda _0+2
   \lambda _1-4\right)+\alpha ^2 \lambda _1^2+\alpha 
   \left(2 \lambda _1+\rho _1-2\right)+1\right)}{\rho _1} \notag\\
   &&+\frac{2}{\alpha  \rho _1} \left(4 \alpha ^5 \lambda _0 \lambda _1^2+4 \alpha ^4 \lambda
   _1 \left(\lambda _1 \lambda _0-\lambda _0-\lambda
   _1\right)+\alpha ^3 \lambda _1 \left(\lambda _1
   \lambda _0+2 \lambda _0-4 \lambda _1+4\right)\right.\notag\\
   &&\hspace{1.3cm}\left.+\alpha
   ^2 \left(2 \lambda _1 \rho _1-\lambda _1^2+2 \lambda
   _0 \lambda _1-2 \lambda _1-2 \lambda
   _0\right)+\alpha  \left(\lambda _1 \rho _1+\lambda
   _0-2 \lambda _1-\rho _1+2\right)+\rho _1-1\right),\notag\\
 \widehat D(z)& = &\frac{2
   \alpha ^3 (2 \alpha +1) \lambda _1 z}{\rho
   _1}-\frac{\left(2 \alpha ^2 \lambda _1+\alpha  \lambda
   _1+1\right) \left(2 \alpha ^2 \lambda _1+\alpha  (\lambda
   _1-2 ) +1\right)}{\rho _1}.\notag
\end{eqnarray}

Now, we consider the composition of the incomplete perturbation of order 1 with the associated of order 1 of
${\cal B}(\alpha)$ in order to recover the Laguerre-Hahn form ${\cal B}(\tau,\lambda,\rho; \alpha)$ given in 
\eqref{CLBesselLH0}, for $\tau=1$.

\vspace{0.25cm}
\noindent $\bullet$ First transformation: $v={\cal B}^{(1)}(\alpha)$.

\vspace{0.15cm}
The transfer matrix is given in \eqref{M_1_ass_Bessel}, and the coefficients of the Riccati equation of $S(v)(z)$ are given in \eqref{SE_1_ass_Bessel}. 

\vspace{0.25cm}
\noindent $\bullet$ Second transformation: $w=v\left(\lambda;\,{0\atop\rho}\,;1\right)$, $\rho\neq 0$.

\vspace{0.15cm}
The input data for the computation of the transfer matrix are the recurrence coefficients of $v$:
$$\widetilde\beta_0=\beta_0+\lambda,\ \widetilde\beta_{n+1}=\beta_{n+1}\ ;\quad \widetilde\gamma_1=\rho\gamma_1,\ \widetilde\gamma_{n+2}=\gamma_{n+2},\quad n\geq 0,$$
with $\beta_{n}$ and $\gamma_{n+1}$ given by \eqref{SE_Bessel}.
The resulting transfer matrix is 
\begin{eqnarray}
&&M\left(\lambda;\,{0\atop\rho}\,;1\right)(z)=
\left(
\begin{array}{cc}
 \frac{4 \alpha }{(\alpha +1)^2 (2 \alpha +1) (2 \alpha +3)} &
   0 \\
\frac{4 \alpha  (\rho -1) z}{(\alpha +1)^2
   (2 \alpha +1) (2 \alpha +3)}+ \frac{4 \left(\alpha ^2 \lambda +\alpha  (\lambda +\rho -1)-\rho +1\right)}{(\alpha +1)^3 (2 \alpha +1)
   (2 \alpha +3)} & \frac{4 \alpha  \rho
   }{(\alpha +1)^2 (2 \alpha +1) (2 \alpha +3)} \\
\end{array}
\right). \label{matpt_Bessel}
\end{eqnarray}
The input data for the computation of the Riccati equation satisfied by $S(w)(z)$ are the preceding matrix and the coefficients of the Riccati equation \eqref{SE_1_ass_Bessel}, the result is
\begin{eqnarray}
e(z)& = & -\frac{16 \rho }{(\alpha +1)^4 (2 \alpha +1)^3 (2 \alpha+3)^2};\notag\\ 
\widehat A (z) & = & z^2 ,\notag\\
\widehat B(z) & = &-\frac{(2 \alpha +1) (\rho -1) z^2}{\rho }\notag\\
&&+ \frac{2 z
   \left(\alpha ^3 \lambda  (\rho -2)+\alpha ^2 (2 \lambda 
   \rho -3 \lambda -2 \rho +2)+\alpha  (\lambda +1)
   (\rho -1)+\rho -1\right)}{\alpha  (\alpha +1)
   \rho }\notag\\  
&& +  \frac{\left(2 \alpha ^3 \lambda +\alpha ^2 (3 \lambda -2)+\alpha 
   (\lambda -2 \rho +1)+1\right)
   \left(2 \alpha ^3 \lambda +\alpha ^2 (3 \lambda +2 \rho
   -2)+\alpha  (\lambda +1)+1\right)}{\alpha
   ^2 (\alpha +1)^2 (2 \alpha +1) \rho },\notag\\
\widehat C(z) & = & -\frac{2 z
   (\alpha  (\rho -2) +\rho -1)}{\rho } -\frac{2 \left(2 \alpha ^3 \lambda +\alpha ^2 (3 \lambda +\rho
   -2)+\alpha  (\lambda -\rho +1)+1\right)}{\alpha  (\alpha +1) \rho }, \notag\\ 
 \widehat D(z) & = & \frac{2 \alpha +1}{\rho }.\notag
\end{eqnarray}
These coefficients are precisely \eqref{SE_LH0_Bessel_A}-\eqref{SE_LH0_Bessel_D} for $\tau =1$.
Moreover, the transfer matrix of the composition of the two transformations
 is given by the following product:
 $$M^{(1)}\left(\lambda;\,{0\atop\rho}\,;1\right)(z)=M\left(\lambda;\,{0\atop\rho}\,;1\right)(z).M^{(1)}(z)=
 \begin{pmatrix}a(z)&b(z)\\c(z)&d(z)\end{pmatrix},$$
 where
\begin{eqnarray}
 a(z) & = &
 \frac{4 \alpha  \left(z+\frac{1}{\alpha }\right)}{(\alpha
   +1)^2 (2 \alpha +1) (2 \alpha +3)} ,\quad b(z)= \frac{4 \alpha
   }{(\alpha +1)^2 (2 \alpha +1) (2 \alpha +3)},\notag \\
c(z) & = & \left(z+\frac{1}{\alpha }\right) \left(
\frac{4 \alpha  (\rho -1) z}{(\alpha +1)^2 (2
   \alpha +1) (2 \alpha +3)}+\frac{4\left(\alpha ^2 \lambda +\alpha ( \lambda +  \rho
   -1) -\rho +1\right)}{(\alpha +1)^3 (2 \alpha +1) (2
   \alpha +3)}
   \right)\notag\\
   &&+\frac{4 \rho }{\alpha  (\alpha +1)^2 (2 \alpha +1)^2 (2
   \alpha +3)},\notag\\
d(z)  & = & \frac{4 \alpha  (\rho -1) z}{(\alpha +1)^2 (2 \alpha
   +1) (2 \alpha +3)} +\frac{4 \left(\alpha ^2
   \lambda +\alpha ( \lambda +\alpha  -1) -\rho
   +1\right)}{(\alpha +1)^3 (2 \alpha +1) (2 \alpha
   +3)}\notag.
\end{eqnarray}

The computation of the Riccati equation of the resulting form $w$ could also be obtained directly from this last transfer matrix and the coefficients of the Riccati equation of ${\cal B}(\alpha)$, given in \eqref{SE_Bessel}.

\vspace{0.5cm}
\noindent\textbf{CHRISTOFFEL TRANSFORMATION}
\vspace{0.25cm}

Next, we present the results for the left multiplication of ${\cal B}(\alpha)$ by $p(z)=(z-c)^n$, for $n=1,2,3,4$: 
$$kv=p(z){\cal B}(\alpha), \quad k=\langle {\cal B}(\alpha), p(z) \rangle.$$
The input data is constituted by $p(z)$,  the moments, and the coefficients of the Riccati equation of ${\cal B}(\alpha)$, given in \eqref{MOM_Bessel} and \eqref{SE_Bessel}, respectively. We remark that this transformation preserves the semiclassical character; thus, the second coefficient of the transformed Riccati equation is equal to zero.

\vspace{0.25cm}
\noindent $\bullet$ $p(z)=z-c$
\begin{eqnarray}
&&M^C(z)=\left(
\begin{array}{cc}
 z-c & 1 \\
 0 & k \\ 
\end{array}
\right), \quad k= -\frac{\alpha  c+1}{\alpha };\quad  e(z)=k;\label{M1_lmz1_Bessel}\\
&&\widehat A(z)=z^2 (z-c),\quad  \widehat B(z)=0,\label{SE_1_lmz1_Bessel_A_B}\\
&& \widehat C(z)=(2 \alpha-1) z^2-2 z ((\alpha-1)  c-1)-2 c,\ 
\widehat D(z)=2 \alpha  z-\frac{\alpha  c ((2 \alpha-1) c+2)}{\alpha  c+1}.\label{SE_1_lmz1_Bessel_C_D}
\end{eqnarray}
\vspace{0.25cm}
\noindent $\bullet$ $p(z)=(z-c)^2$
\begin{eqnarray}
&&M^C(z)=\left(
\begin{array}{cc}
(z-c)^2 & z-\frac{2 \alpha  c+1}{\alpha } \\
 0 & k \\
\end{array}
\right),\quad k=\frac{\alpha  (2 \alpha +1) c^2+2 (2 \alpha +1) c+2}{\alpha  (2 \alpha +1)};\label{M2_lmz1_Bessel}\\
&& e(z)=-k(c-z)\label{nf_Bessel_a}\\
&&\widehat A(z)=z^2(z-1),\quad  \widehat B(z)=0,\quad 
\widehat C(z)=-2 \left(-\alpha  z^2+z( (\alpha-1)  c-1)+c\right)\label{SE_2_lmz1_Bessel_A_B}\\
&&   \widehat D(z)=(2 \alpha +1) z-\frac{(2 \alpha +1) c \left(\alpha  (2 \alpha -1) c^2+4 \alpha  c+2\right)}{\alpha  (2 \alpha +1) c^2+2 (2 \alpha +1) c+2}. \label{SE_2_lmz1_Bessel_C_D}
\end{eqnarray}
\vspace{0.25cm}
\noindent $\bullet$ $p(z)=(z-c)^3$
\begin{eqnarray}
&&M^C(z)=\left(
\begin{array}{cc}
 (z-c)^3 & z^2-\frac{z (3 \alpha  c+1)}{\alpha } +\frac{3 \alpha  (2 \alpha +1) c^2+3 (2 \alpha +1) c+2}{\alpha  (2 \alpha
   +1)}\\
 0 & k \\
\end{array}
\right),\notag\\
&& k=-\frac{\alpha  (\alpha +1) (2 \alpha +1) c^3+3 (\alpha +1)
   (2 \alpha +1) c^2+6 (\alpha +1) c+2}{\alpha  (\alpha +1) (2 \alpha +1)};\quad
e(z)=k(c-z)^2;\notag\\
&&\widehat A(z)=z^2(z-c),\quad  \widehat B(z)=0,\quad 
\widehat C(z)=(2 \alpha+1) z^2-2 z ((\alpha  -1)c-1)-2 c,\notag\\
   && 
 \widehat D(z)=2 (\alpha +1) z-\frac{(\alpha +1) c
   \left(\alpha  (2 \alpha -1) (2 \alpha +1) c^3+6 \alpha  (2
   \alpha +1) c^2+6 (2 \alpha +1) c+4\right)}{\alpha  (\alpha +1) (2 \alpha +1) c^3+3 (\alpha +1)
   (2 \alpha +1) c^2+6 (\alpha +1) c+2}.\notag
\end{eqnarray}
\vspace{0.25cm}
\noindent $\bullet$ $p(z)=(z-c)^4$,
\begin{eqnarray}
a(z)& = & (z-c)^4, \notag\\
b(z) & = &   z^3-\frac{z^2 (4 \alpha  c+1)}{\alpha }+\frac{2 z
   \left(3 \alpha  (2 \alpha +1) c^2+2 (2 \alpha +1) c+1\right)}{\alpha  (2 \alpha +1)}\notag\\
   &&-\frac{2 \left(2 \alpha  (\alpha +1) (2 \alpha +1) c^3+3 (\alpha +1)
   (2 \alpha +1) c^2+4 (\alpha +1) c+11\right)}{\alpha  (\alpha +1) (2 \alpha
   +1)} ,\notag\\
c(z) & = &   0,  \quad d(z)=k; \notag\\ 
\quad k & = & \Big(\alpha  (\alpha +1) (2 \alpha +1) (2 \alpha +3) c^4+4
   (\alpha +1) (2 \alpha +1) (2 \alpha +3) c^3+12
   (\alpha +1) (2 \alpha +3) c^2\notag\\
   &&+8 (2 \alpha +3) c+4\Big)/\Big(\alpha 
   (\alpha +1) (2 \alpha +1) (2 \alpha +3)\Big) ;\notag\\
  e(z) & = &k(c-z)^3;\notag\\
\widehat A(z) & = & z^2(z-c),\quad  \widehat B=0,\quad  \widehat C(z)=2\left( (\alpha +1) z^2- z ((\alpha-1)  c-1)- c\right),\notag\\ 
 \widehat D(z) & = & (2 \alpha +3) \Big(z-c
   \left(\alpha  (\alpha +1) (2 \alpha -1) (2 \alpha +1) c^4+8
   \alpha  (\alpha +1) (2 \alpha +1) c^3\right.\notag\\
   &&\hspace{1.5cm}+12 (\alpha
   +1) (2 \alpha +1) c^2+16 (\alpha +1) c+4\Big)/\notag\\
&&\Big(\alpha  (\alpha +1) (2 \alpha +1) (2 \alpha +3) c^4+4
   (\alpha +1) (2 \alpha +1) (2 \alpha +3) c^3+12
   (\alpha +1) (2 \alpha +3) c^2\notag\\
   &&+8 (2 \alpha +3) c+4\Big).\notag
\end{eqnarray}

\vspace{0.25cm}
Now, we consider the composition of two Christoffel transformations, both with polynomial $p(z)=z-c$.

\vspace{0.25cm}
\noindent $\bullet$ First transformation: $k_0v=(z-c){\cal B}(\alpha)$, with
$k_0=<{\cal B}(\alpha),z-c>$.

\vspace{0.15cm}
The transfer matrix is given in \eqref{M1_lmz1_Bessel}, and the coefficients of the Riccati equation of $S(v)(z)$ are given in \eqref{SE_1_lmz1_Bessel_A_B}-\eqref{SE_1_lmz1_Bessel_C_D}. 

\vspace{0.25cm}
\noindent $\bullet$ Second transformation: $k_1w=(z-c)v$, with 
$k_1=<v,z-c>$.

\vspace{0.15cm}
The input data for the computation of the transfer matrix are the moments of $v$ given by \cite{Maroni-1991}
$$(v)_n=\frac{1}{k_0}\Big(({\cal B}(\alpha))_{n+1}-({\cal B}(\alpha))_{n}\Big),\quad n\geq 0,$$
where $({\cal B}(\alpha))_{n}$ are given by \eqref{MOM_Bessel}.
The transfer matrix is
$${M_C}_1(z)=\left(
\begin{array}{cc}
 z-c & 1 \\
 0 & k_1 \\
\end{array}
\right), \quad k_1= -\frac{\alpha  (2 \alpha +1) c^2+2 (2 \alpha +1) c+2}{(2 \alpha +1) (\alpha  c+1)}.$$
The input data for the computation of the Riccati equation satisfied by $S(w)(z)$ are the preceding matrix and the coefficients of the Riccati equation \eqref{SE_1_lmz1_Bessel_A_B}-\eqref{SE_1_lmz1_Bessel_C_D}. The results are
 identical to \eqref{SE_2_lmz1_Bessel_A_B}-\eqref{SE_2_lmz1_Bessel_C_D}, but  the following normalization factor is different from \eqref{nf_Bessel_a}.
\begin{eqnarray}
e(z)& = & \frac{\left((\alpha +1) (2 \alpha +1) c+ 2\alpha +3\right) (c-z)}{(\alpha +1) (2 \alpha +1)}.\notag
\end{eqnarray}
The transfer matrix of the composition is given by the following product 
$${M_C}_1(z).M_C(z)=\left(
\begin{array}{cc}
 (z-c)^2 & z-\frac{\alpha  c+1}{\alpha }-c \\
 0 & k \\
\end{array}
\right),$$
which is identical to \eqref{M2_lmz1_Bessel} and corresponds to the direct transformation 
$k u=(z-c)^2{\cal B}(\alpha)$, with 
$$k=k_0k_1=\frac{\alpha  (2 \alpha +1) c^2+2 (2 \alpha +1) c+2}{\alpha  (2 \alpha +1)}.$$ 

\vspace{0.5cm}
\noindent\textbf{GERONIMUS TRANSFORMATION}
\vspace{0.25cm}

Next, we present the results for the inverse problem of the left multiplication of ${\cal B}(\alpha)$ by the polynomials
$q(z)=(z-c)^n$, for $n=1,2$ \cite{Beghdadi-1997,Maroni-1990}. This transformation preserves the semi-classical character.

\vspace{0.25cm}
\noindent $\bullet$ $q(z)=z-c$, $\quad(x-c)v=k{\cal B}(\alpha).$
\vspace{0.25cm} 

\noindent The input data is constituted by $q(z)$, the moments of $v$ given by 
\begin{equation}\label{mv0n}
(v)_n=c^n+k\sum_{\nu=0}^{n-1}c^{n-1-\nu}({\cal B}(\alpha))_{\nu},\ n\geq 1,
\end{equation}
and the coefficients of the Riccati equation of ${\cal B}(\alpha)$ given in \eqref{SE_Bessel}. 
The first moments of $v$ are
$$\left\{(v)_n\right\}_{n=0,1,2,3}=\left\{1,\  c+k,\  c^2+c k-\frac{k}{\alpha },\  c^3+c^2
   k-\frac{c k}{\alpha }+\frac{2 k}{\alpha  (2
   \alpha +1)}\right\}.$$
Results are
\begin{eqnarray}
&&M_G(z)=\left(
\begin{array}{cc}
k & -1 \\
 0 & z-c \\
\end{array}
\right); \label{M1_lmz1_InvPb_Bessel}\\
&&e(z)=k ;\label{SE_lmz1_InvPb_Bessel_e}\\
&&
\widehat A(z)=(z-c)z^2,\quad  \widehat B(z)=0,\quad 
\widehat C(z)=(2 \alpha-3) z^2-2 z ((\alpha  -1)c-1)-2 c, \label{SE_lmz1_InvPb_Bessel_A_B_C}\\
   && \widehat D(z)=2 (\alpha -1)z+(2 \alpha  -1)k+2.\label{SE_lmz1_InvPb_Bessel_D}
\end{eqnarray}

\vspace{0.25cm}
\noindent $\bullet$ $q(z)=(z-c)^2$, $\quad (z-c)^2v=k{\cal B}(\alpha).$ 
\vspace{0.25cm}

\noindent The input data is constituted by $q(z)$, the moments of $v$ given by   
$$(v)_{n+2}=c^{n+2}+(n+2)\left((v)_1-c \right)c^{n+1}+k\sum_{\nu=0}^{n}c^{n-\nu}(n-\nu+1)(v)_{\nu},\ n\geq 0,$$
with $(v)_0=1$,  and $(v)_1$ free; and the coefficients of the Riccati equation of ${\cal B}(\alpha)$ given  in \eqref{SE_Bessel}.
The first moments of $v$ are
$$\left\{(v)_n\right\}_{n=0,1,2,3}=\left\{1,\  (v)_1,\  -c^2+2 c (v)_1+k,\  -2 c^3+3 c^2 (v)_1+2 c
   k-\frac{k}{\alpha }\right\}.$$
The results are
\begin{eqnarray}
&&M_G(z)=\left(
\begin{array}{cc}
 k & -z+2 c-v_1 \\
 0 & (z-c)^2 \\
\end{array}
\right);\label{M2_lmz1_InvPb_Bessel}\\
&& e(z)= k;\label{SE2_lmz1_InvPb_Bessel_e}\\
&&\widehat A(z)=(z-c)^2z^2,\quad  \widehat B(z)=0,\label{SE2_lmz1_InvPb_Bessel_A_B}\\
&& \widehat C(z)=2 (\alpha -2)
   z^3-2 z^2 ((2 \alpha -3) c-1)+2 c z ((\alpha -1) c-2)+2 c^2,\label{SE2_lmz1_InvPb_Bessel_C}\\ 
&&\widehat D(z)=(2 \alpha -3) z^2-2 z \left((2 \alpha  -2) c+(-\alpha +1)v_1-1\right)-4 c+(2 \alpha -1) k+2 v_1.\label{SE2_lmz1_InvPb_Bessel_D}
\end{eqnarray}

\vspace{0.25cm}
Now, we consider the composition of two Geronimus transformations, both with polynomial $q(z)=z-c$.

\vspace{0.25cm}
\noindent $\bullet$ First transformation: $(z-c)v=k_0{\cal B}(\alpha)$

\vspace{0.15cm}
The transfer matrix is given in \eqref{M1_lmz1_InvPb_Bessel}; the normalization factor and the coefficients of the Riccati equation of $S(v)(z)$ are given in 
\eqref{SE_lmz1_InvPb_Bessel_e}-\eqref{SE_lmz1_InvPb_Bessel_D}, with $k$ replaced by $k_0$. 

\vspace{0.25cm}
\noindent $\bullet$ Second transformation: $(z-c)w=k_1v$

\vspace{0.15cm}
The input data for the computation of the transfer matrix are the moments of $w$ given by
$$(w)_n=c^n+k_1\sum_{\nu=0}^{n-1}c^{n-1-\nu}(v)_{\nu},\ n\geq 1$$
The transfer matrix is
$${M_G}_1(z)=\left(
\begin{array}{cc}
 k_1 & -1 \\
 0 & z-c \\
\end{array}
\right).$$
The input data for the computation of the Riccati equation satisfied by $S(w)(z)$ are the preceding matrix and the coefficients of the Riccati equation \eqref{SE2_lmz1_InvPb_Bessel_A_B}-\eqref{SE2_lmz1_InvPb_Bessel_D}. The result is
\begin{eqnarray}
&&e(z) = k_1;\label{SE12_lmz1_InvPb_Bessel_e}\\
&&\widehat A(z)=(z-c)^2z^2,\quad \widehat B(z)=0,\quad \widehat C(z)=-2 z^3+4 c
   z^2-2 \left(c^2+1\right) z+2 c,\notag\\
&& \widehat D(z)=-2z^2+2 z \left(c-k_1\right)-2 k_0 k_1-1. \notag
\end{eqnarray}
These coefficients are identical to \eqref{SE2_lmz1_InvPb_Bessel_A_B}-\eqref{SE2_lmz1_InvPb_Bessel_D}, since $k=k_0k_1$ and $k_1=(v)_1-c$, but the normalization factors \eqref{SE2_lmz1_InvPb_Bessel_e} and \eqref{SE12_lmz1_InvPb_Bessel_e}  are different.
The product of the two matrices gives the transfer matrix of the composition 
$${M_G}_1(z).M^G_q(z)=
\left(\begin{array}{cc}
 k_1 & -1 \\
 0 & z-c \\
\end{array}
\right).
\left(
\begin{array}{cc}
k_0 & -1 \\
 0 & z-c \\
\end{array}
\right)=
\left(
\begin{array}{cc}
 k_0 k_1 & c-k_1-z \\
 0 & (z-c)^2 \\
\end{array}
\right)
,$$
which is identical to \eqref{M2_lmz1_InvPb_Bessel}, 
 and corresponds to the direct transformation  $(z-1)^2w=k{\cal B}(\alpha)$.

\vspace{0.5cm}
\noindent\textbf{INVERSE}
\vspace{0.25cm}

Next, we present the results for the inverse of ${\cal B}(\alpha)$:
$v=({\cal B}(\alpha))^{-1}.$ 

The input data for the computation of the coefficients of the Riccati equation of $S(v)(z)$ are the transfer matrix 
\eqref{matrix-inverse}  and the coefficients of the Riccati equation of ${\cal B}(\alpha)$ given in \eqref{SE_Bessel}. The result is
\begin{eqnarray}
&& e(z)=-z^2;\quad
\widehat A(z)=z^2,\quad  \widehat B(z)=(1-2 \alpha ) z^2,\quad  \widehat C(z)=-2 \alpha  z-2,\quad \widehat D(z)=0.\label{SE_INV_Bessel}
\end{eqnarray}

\vspace{0.25cm}
Now, we consider the composition of the inverse with itself: $w=v^{-1}$. 

The input data for the computation of the coefficients of the Riccati equation of $S(w)(z)$ is the matrix given in \eqref{matrix-inverse} and the coefficients given in 
\eqref{SE_INV_Bessel}. The result is
$$e(z)=z^4;\quad \widehat A(z)=z^2, \quad \widehat  B(z)=0, \quad \widehat C(z)=2 (\alpha -1) z+2, \quad \widehat  D(z)=2 \alpha -1,$$
and we recover the coefficients of ${\cal B}(\alpha)$ given in \eqref{SE_Bessel}.

\vspace{0.5cm}
\noindent\textbf{ADJUNCTION of DIRAC MASSES}
\vspace{0.25cm}

Next, we present the results for the adjunction of a Dirac mass to ${\cal B}(\alpha)$:
$$v={\cal B}(\alpha)+\mu \delta_{\rho}.$$ 
We remark that this transformation preserves the semiclassical character.
The input data is constituted by the coefficients of the Riccati equation of ${\cal B}(\alpha)$ given in \eqref{SE_Bessel}.
The transfer matrix is given in \eqref{matrix-d1}. The coefficients of the Riccati equation of $S(v)(z)$ are
\begin{eqnarray}
&& e(z)=1;\notag\\
&& \widehat A(z)=z^2 (z-\rho )^2,\quad  \widehat B(z)=0,\quad
 \widehat C(z)=2 ((\alpha -1) z+1) (z-\rho )^2,\notag\\ 
&&\widehat D(z)=(2 \alpha -1)
   (\mu +1) z^2-2 z (\alpha  (\mu +2) \rho +\mu  (-\rho )-\mu -\rho)+\rho  (2 \alpha  \rho -2 \mu -\rho ).\notag
\end{eqnarray}
Next, we give the results for the composition of the adjunction of two Dirac masses to  ${\cal B}(\alpha)$: 
$$v={\cal B}(\alpha)+\mu_1 \delta_{\rho_1}+\mu_2 \delta_{\rho_2}.$$
The transfer matrix is given by the following product that is commutative
\begin{eqnarray}
&&M_{\mu_1\delta_{\beta_1}} .M_{\mu_2\delta_{\beta_2}}(z)=\left(
\begin{array}{cc}
 \left(z-\beta _1\right) \left(z-\beta _2\right) & -\mu
   _1 \left(z-\beta _2\right)-\mu _2 \left(z-\beta
   _1\right) \\
 0 & \left(z-\beta _1\right) \left(z-\beta _2\right). \\
\end{array}
\right).\notag
\end{eqnarray}

The normalization factors and the coefficients of the Riccati equation of $S(v)(z)$ are
\begin{eqnarray}
&&e(\mu_1,\rho_1)(z)  =  1,\quad e(\mu_2,\rho_2)(z) = 1;\notag
\end{eqnarray}
\begin{eqnarray}
\widehat A(z) & = & z^2 \left(z-\rho _1\right){}^2 \left(z-\rho
   _2\right){}^2,\quad \widehat B(z) = 0,\quad
\widehat C(z)=2 ((\alpha-1)  z+1) \left(z-\rho _1\right){}^2
   \left(z-\rho _2\right){}^2,\notag\\
\widehat D(z) & = & 
(2 \alpha -1) \left(\mu _1+\mu
   _2+1\right) z^4\notag\\
   &&-2 z^3 \left(\alpha  \left(\mu _1 \rho _1+2 \mu _2 \rho _1+2 \mu
   _1 \rho _2+\mu _2 \rho _2+2 \rho _1+2 \rho
   _2\right)\right.\notag\\
   &&\hspace{1.0cm}\left.-\mu _1 \rho _1-\mu _1 \rho
   _2-\mu _2 \rho _1-\mu _2 \rho _2-\mu _1-\mu
   _2-\rho _1-\rho _2\right)\notag\\
   &&+z^2 \left(2 \alpha  \rho _2 \left(\rho _1+\rho _2\right) \rho
   _1-2 \rho _2 \rho _1^2-\rho _1^2-2 \rho _2^2 \rho
   _1-4 \rho _2 \rho _1-\rho _2^2\right)\notag\\
   &&-2 z \left(\alpha  \rho _2 \rho _1 \left(\mu _2 \rho _1+\mu _1
   \rho _2+2 \rho _1+2 \rho _2\right)\right.\notag\\
   &&\left.\hspace{0.8cm}-\mu _2 \rho
   _1^2-\mu _2 \rho _2 \rho _1^2-\mu _1 \rho _2^2
   \rho _1-2 \mu _1 \rho _2 \rho _1-2 \mu _2 \rho _2
   \rho _1-\mu _1 \rho _2^2-\rho _2 \rho _1^2-\rho
   _2^2 \rho _1\right)\notag\\
   &&+\rho _1 \rho _2 \left(2 \alpha  \rho _2 \rho _1-2 \mu
   _2 \rho _1-2 \mu _1 \rho _2-\rho _2 \rho
   _1\right).\notag
   \end{eqnarray}

\vspace{0.5cm}
\noindent\textbf{ADJUNCTION of the DERIVATIVE of DIRAC MASSES}
\vspace{0.25cm}

Next, we present the results for the adjunction of the derivative of a Dirac mass to ${\cal B}(\alpha)$: 
$$v={\cal B}(\alpha)+\mu \delta'_{\beta}.$$
We remark that this transformation preserves the semiclassical character.
The input data is constituted by the coefficients of the Riccati equation of ${\cal B}(\alpha)$ given in \eqref{SE_Bessel}.
The transfer matrix is given in \eqref{matrix-d2}. The normalization factor and the coefficients of the Riccati equation of $S(v)(z)$ are
\begin{eqnarray}
e(z) & = & z-\rho;\notag\\
\widehat A(z) & = & z^2 (z-\rho )^3,\quad  \widehat B(z)=0,\quad 
 \widehat C(z) = 2 ((\alpha-1)  z+1) (z-\rho )^3,\notag\\ 
\widehat D(z)&=&(2 \alpha -1) z^3+z^2 (3 \rho -2 \alpha  (\mu +3 \rho ))+z \left(2 \alpha  \rho  (\mu +3 \rho )-2 \mu  \rho -2 \mu -3
   \rho ^2\right)\notag\\
   &&+\rho  \left(-2 \alpha  \rho ^2+2 \mu +\rho
   ^2\right).\notag
\end{eqnarray}

Next, we present the results for the composition of the adjunction of the derivatives of two Dirac masses to 
${\cal B}(\alpha)$: 
$$v={\cal B}(\alpha)+\mu_1 \delta'_{\beta_1}+\mu_2 \delta'_{\beta_2}.$$
The input data are the coefficients of the Riccati equation of ${\cal B}(\alpha)$ given in \eqref{SE_Bessel}.
The transfer matrix is given by the following product that is commutative
\begin{eqnarray}
&&M_{\mu_1\delta'_{\beta_1}}. M_{\mu_2\delta'_{\beta_2}}(z)=\left(
\begin{array}{cc}
 \left(z-\beta _1\right){}^2 \left(z-\beta _2\right){}^2 & \mu
   _2 \left(z-\beta _1\right){}^2+\mu _1 \left(z-\beta
   _2\right){}^2 \\
 0 & \left(z-\beta _1\right){}^2 \left(z-\beta _2\right){}^2
   \\
\end{array}
\right).\notag
\end{eqnarray}
The normalization factor and the coefficients of the Riccati equation of $S(v)(z)$ are
\begin{eqnarray}
&&e(\mu_1,\rho_1)(z) = z-\rho_1,\quad e(\mu_2,\rho_2)(z) = z-\rho_2,\notag
\end{eqnarray}
\begin{eqnarray}
\widehat A(z) & = & z^2 \left(z-\rho _1\right){}^3 \left(z-\rho
   _2\right){}^3,\quad 
\widehat B(z) = 0,\quad
\widehat C(z) = 2 ((\alpha -1) z+1) \left(z-\rho _1\right){}^3
   \left(z-\rho _2\right){}^3,\notag\\
\widehat D(z) & = & (2 \alpha -1) z^6+z^5
   \left(3 \left(\rho _1+\rho _2\right)-2 \alpha  \left(\mu
   _1+\mu _2+3 \rho _1+3 \rho _2\right)\right)\notag\\
   &&+z^4 \left(2 \alpha  \left(\mu _1 \rho _1+3 \mu _2 \rho _1+3 \mu
   _1 \rho _2+\mu _2 \rho _2+3 \rho _1^2+9 \rho _2
   \rho _1+3 \rho _2^2\right)\right.\notag\\
   &&\hspace{1.0cm}\left.-2 \mu _1 \rho _1-2 \mu
   _2 \rho _2-2 \mu _1-2 \mu _2-3 \rho _1^2-9 \rho _2
   \rho _1-3 \rho _2^2\right)\notag\\
   &&+z^3
   \left(-2 \alpha  \left(\rho _1+\rho _2\right) \left(3 \mu
   _2 \rho _1+3 \mu _1 \rho _2+\rho _1^2+8 \rho _2
   \rho _1+\rho _2^2\right)\right.\notag\\
   &&\hspace{1.0cm}\left.+2 \mu _1 \rho _1+6 \mu _2
   \rho _1+6 \mu _1 \rho _2 \rho _1+6 \mu _2 \rho _2
   \rho _1+6 \mu _1 \rho _2+2 \mu _2 \rho _2+\rho
   _1^3+9 \rho _2 \rho _1^2+9 \rho _2^2 \rho _1+\rho
   _2^3\right)\notag\\
   &&+z^2 \left(2 \alpha  \left(\mu _2 \rho _1^3+3 \mu _2 \rho _2
   \rho _1^2+3 \mu _1 \rho _2^2 \rho _1+\mu _1 \rho
   _2^3+3 \rho _2 \rho _1^3+9 \rho _2^2 \rho _1^2+3
   \rho _2^3 \rho _1\right)\right.\notag\\
   &&\hspace{1.0cm}\left.-3 \left(2 \mu _2 \rho
   _1^2+2 \mu _2 \rho _2 \rho _1^2+2 \mu _1 \rho _2^2
   \rho _1+2 \mu _1 \rho _2 \rho _1+2 \mu _2 \rho _2
   \rho _1+2 \mu _1 \rho _2^2+\rho _2 \rho _1^3+3
   \rho _2^2 \rho _1^2+\rho _2^3 \rho _1\right)\right)\notag\\
   &&+z \left(-2 \alpha  \rho _2 \rho _1 \left(\mu _2 \rho _1^2+\mu
   _1 \rho _2^2+3 \rho _2 \rho _1^2+3 \rho _2^2 \rho
   _1\right)\right.\notag\\
   &&\hspace{1.0cm}\left.+2 \mu _2 \rho _1^3+2 \mu _2 \rho _2 \rho
   _1^3+6 \mu _2 \rho _2 \rho _1^2+2 \mu _1 \rho _2^3
   \rho _1+6 \mu _1 \rho _2^2 \rho _1+2 \mu _1 \rho
   _2^3+3 \rho _2^2 \rho _1^3+3 \rho _2^3 \rho _1^2\right)\notag\\
   &&-\rho _1 \rho _2 \left(-2 \alpha  \rho _2^2 \rho
   _1^2+2 \mu _2 \rho _1^2+2 \mu _1 \rho _2^2+\rho
   _2^2 \rho _1^2\right).\notag
   \end{eqnarray}
Next, we present the results for the composition of the adjunction of a Dirac mass with the adjunction of the derivative of a Dirac mass:
$$v={\cal B}(\alpha)+\mu_1 \delta_{\beta_1}+\mu_2 \delta'_{\beta_2}.$$
The input data is constituted by the coefficients of the Riccati equation of ${\cal B}(\alpha)$ given in \eqref{SE_Bessel}.
The transfer matrix is given by the following product that is commutative
\begin{eqnarray}
M_{\mu_2\delta'_{\beta_2}}(z).M_{\mu_1\delta_{\beta_1}}(z) & = &
\left(
\begin{array}{cc}
 \left(z-\beta _1\right) \left(z-\beta _2\right){}^2 & \mu _2
   \left(z-\beta _1\right)-\mu _1 \left(z-\beta _2\right){}^2
   \\
 0 & \left(z-\beta _1\right) \left(z-\beta _2\right){}^2 \\
\end{array}
\right).\notag
\end{eqnarray}
 The normalization factors and the coefficients of the Riccati equation of $S(v)(z)$ are
 $$e(\mu_1,\rho_1)(z)= 1
;\quad e(\mu_2,\rho_2)(z)=z-\rho _2;$$
\begin{eqnarray}
\widehat A(z) & = & z^2 \left(z-\rho _1\right){}^2 \left(z-\rho
   _2\right){}^3,\quad
\widehat B(z) = 0,\quad 
\widehat C(z) = 2 ((\alpha-1)  z+1) \left(z-\rho _1\right){}^2
   \left(z-\rho _2\right){}^3,\notag\\
\widehat D(z) & = &
(2 \alpha -1) \left(\mu _1+1\right)
   z^5\notag\\
   &&+z^4 \left(-2 \alpha  \left(\mu _1 \rho _1+3 \mu _1 \rho _2+\mu
   _2+2 \rho _1+3 \rho _2\right)+2 \mu _1 \rho _1+3
   \mu _1 \rho _2+2 \mu _1+2 \rho _1+3 \rho _2\right)\notag\\
   &&+z^3
   \left(2 \alpha  \left(2 \mu _2 \rho _1+3 \mu _1 \rho _2
   \rho _1+3 \mu _1 \rho _2^2+\mu _2 \rho _2+\rho
   _1^2+6 \rho _2 \rho _1+3 \rho _2^2\right)\right.\notag\\
   &&\hspace{1.0cm}\left.-2 \mu _1
   \rho _1-6 \mu _1 \rho _2 \rho _1-3 \mu _1 \rho
   _2^2-6 \mu _1 \rho _2-2 \mu _2 \rho _2-2 \mu
   _2-\rho _1^2-6 \rho _2 \rho _1-3 \rho _2^2\right)\notag\\
   &&+z^2 \left(-2 \alpha  \left(\mu _1 \rho _2^3+3 \mu _1 \rho _1
   \rho _2^2+2 \mu _2 \rho _1 \rho _2+\mu _2 \rho
   _1^2+\rho _2^3+6 \rho _1 \rho _2^2+3 \rho _1^2
   \rho _2\right)+\mu _1 \rho _2^3+6 \mu _1 \rho
   _2^2\right.\notag\\
   &&\hspace{1.0cm}\left.+6 \mu _1 \rho _1 \rho _2^2+2 \mu _2 \rho _2+6
   \mu _1 \rho _1 \rho _2+4 \mu _2 \rho _1 \rho _2+4
   \mu _2 \rho _1+\rho _2^3+6 \rho _1 \rho _2^2+3
   \rho _1^2 \rho _2\right)\notag\\
   &&+z \left(2 \alpha  \rho _1 \rho _2 \left(\mu _1 \rho _2^2+\mu
   _2 \rho _1+2 \rho _2^2+3 \rho _1 \rho _2\right)\right.\notag\\
   &&\hspace{1.0cm}\left.-2
   \mu _1 \rho _2^3-2 \mu _1 \rho _1 \rho _2^3-6 \mu
   _1 \rho _1 \rho _2^2-2 \mu _2 \rho _1^2 \rho _2-4
   \mu _2 \rho _1 \rho _2-2 \mu _2 \rho _1^2-2 \rho
   _1 \rho _2^3-3 \rho _1^2 \rho _2^2\right)\notag\\
   &&+\rho _1 \rho _2 \left(-2 \alpha  \rho _1 \rho _2^2+2
   \mu _1 \rho _2^2+2 \mu _2 \rho _1+\rho _1 \rho
   _2^2\right).\notag
\end{eqnarray}
\vspace{0.15cm}

\noindent\textbf{COMPOSITION of three transformations}
\vspace{0.25cm}

At last, we consider the left multiplication by $p(z)=z-c$ of the Laguerre-Hahn form of class 0 analogous to Bessel Case 1, ${\cal B}(\tau,\lambda,\rho;\alpha)$,  given in \eqref{CLBesselLH0} for $\tau=1$: 
$$ kv=p(z){\cal B}(1,\lambda,\rho;\alpha).$$
The input data for the computation of the transfer matrix of $v$ are the moments given in \eqref{MOM_LHBessel1_01}-\eqref{MOM_LHBessel1_2} for $\tau=1$. The transfer matrix is 
\begin{eqnarray}
&& M_C(z)=\left(
\begin{array}{cc}
 z-c & 1 \\
 0 & k \\
\end{array}
\right), \quad k=-\frac{\alpha ^2 (c-\lambda )+\alpha  (c-\lambda +1)-1}{\alpha  (\alpha
   +1)}. \label{M_LH0Bessel1_1_lm}
\end{eqnarray}
The coefficients of the Riccati equation corresponding to the composition of this transformation with the preceding  incomplete perturbation of order 1 of the associated of order 1 of the classical Bessel form ${\cal B}(\alpha)$ can be determined by multiplying this last matrix by the matrices given in  \eqref{matpt_Bessel}, and \eqref{M_1_ass_Bessel}, respectively,
$$M(z)=M_C(z).M\left(\lambda;\,{0\atop\rho}\,;1\right)(z). M^{(1)}(z)=
\left(\begin{array}{cc} 
a(z) & b(z) \\
c(z) & d(z)
\end{array}
\right),$$
where
\begin{eqnarray}
&& a(z)=
 \frac{4 \left(2 \alpha ^3 z (\lambda +\rho  z)+\alpha
   ^2 (z+2) (\lambda +\rho  z)+\alpha  (\lambda +\rho
    z)-(2 \alpha +1) \alpha  c (\alpha 
   z+1)+\rho \right)}{\alpha  (\alpha +1)^2 (2 \alpha +1)^2
   (2 \alpha +3)}, \notag\\
 &&  b(z)= \frac{4 \alpha  (-c+\lambda +\rho
    z)}{(\alpha +1)^2 \left(4 \alpha ^2+8 \alpha
   +3\right)} ,\notag\\
&&c(z)= -\frac{4 \left(\alpha ^2 (c-\lambda )+\alpha 
   (c-\lambda +1)-1\right)} {\alpha ^2 (\alpha +1)^3
   (2 \alpha +1)^2 (2 \alpha +3)}\notag\\
   &&\hspace{1.5cm}
   \left((2 \alpha +1) \alpha ^2
   (\rho -1) z^2+(2 \alpha +1) \alpha  z (\alpha 
   \lambda +\rho -1)+2 \alpha ^2 \lambda
   +\alpha  \lambda +\rho \right),\notag\\
   &&d(z)=  -\frac{4
   \left(\alpha ^2 (c-\lambda )+\alpha  (c-\lambda
   +1)-1\right) (\lambda +(\rho -1) z)}{(\alpha +1)^3
   \left(4 \alpha ^2+8 \alpha +3\right)} .\notag
\end{eqnarray}
The coefficients of the Riccati equation corresponding to the composition of the preceding three transformations can be obtained from this last matrix and the coefficients of the Riccati equation of ${\cal B}(\alpha)$ given in \eqref{SE_Bessel}. They are
\begin{eqnarray}
e(z)& =& \frac{16 \rho  \left(\alpha ^2 (c-\lambda )+\alpha  (c-\lambda +1)-1\right)}{\alpha  (\alpha +1)^5 (2 \alpha +1)^3(2 \alpha +3)^2}; \notag\\
\widehat A(z) & =& z^2 (c-z), \notag\\
\widehat B(z) & =&\frac{(2 \alpha +1) (\rho
   -1) z^2 \left(\alpha ^2 (c-\lambda )+\alpha  (c-\lambda +1)-1\right)}{\alpha 
   (\alpha +1) \rho }\notag\\
   &&-\frac{2 z \left(\alpha ^2 \lambda  (\rho -2)+\alpha  (\rho -1)
   (\lambda -\rho )+(\rho -1) \rho\right)
   \left(\alpha ^2 (c-\lambda )+\alpha  (c-\lambda +1)-1\right)}{\alpha ^2 (\alpha
   +1) \rho }\notag\\
 &&  -\frac{\left(2 \alpha ^2 \lambda +\alpha  \lambda
   +\rho \right) \left(2 \alpha ^2 \lambda +\alpha  (\lambda -2 \rho )+\rho \right)
   \left(\alpha ^2 (c-\lambda )+\alpha  (c-\lambda +1)-1\right)}{\alpha ^3 (\alpha
   +1) (2 \alpha +1) \rho }\notag\\
\widehat C(z) & =&(2 \alpha +1) z^2\notag\\
 &&+\frac{2 z \left(\alpha ^2 (c \rho -2 c-2 \lambda  \rho +2 \lambda
   )+\alpha  \left(c \rho -c-2 \lambda  \rho +\lambda
   +2 \rho ^2-\rho \right)-\rho  (2 \rho -1) \right)}{\alpha  \rho } \notag\\
&&+\frac{2 \left(4 \alpha ^4 \lambda  (c-\lambda )+2 \alpha ^3 \left(2
   c \lambda -c \rho -2 \lambda ^2+2 \lambda  \rho
   \right)+\alpha ^2 \left(c \lambda +c \rho -\lambda
   ^2-2 \lambda  \rho \right)\right)}{\alpha ^2 (2 \alpha +1) \rho}\notag\\
   &&+\frac{2\left(\alpha  \rho  (c-2 \lambda +2 \rho )-\rho ^2\right)}{\alpha ^2 (2 \alpha +1) \rho},\notag\\
\widehat D(z) & =& \frac{2 (\alpha +1) z \left(\alpha ^2 (c-\lambda )+\alpha  (c-\lambda +\rho
   )-\rho\right)}{\alpha ^2 (c-\lambda )+\alpha  (c-\lambda +1)-1}\notag\\
   &&-\frac{(\alpha +1) \left(2 \alpha ^2 (c-\lambda )+\alpha  (c-\lambda )-\rho
   \right) \left(2 \alpha ^2 (c-\lambda )+\alpha  (c-\lambda +2 \rho
   )-\rho \right)}{\alpha  (2 \alpha +1) \rho 
   \left(\alpha ^2 (c-\lambda )+\alpha  (c-\lambda +1)-1\right)}.\notag
\end{eqnarray}

Alternatively, these coefficients can also be obtained from the transfer matrix \eqref{M_LH0Bessel1_1_lm} and the coefficients of the Riccati equation of ${\cal B}(1,\lambda,\rho;\alpha)$, given in \eqref{SE_LH0_Bessel_A}-\eqref{SE_LH0_Bessel_D}.

\section{Conclusion}

In this paper, we have investigated the stability of Laguerre-Hahn forms under rational spectral transformations and derived explicit formulas for the coefficients of the corresponding transformed Riccati equations. Several particular transformations have been examined, with special attention given to the semiclassical case. We have also extended these results to finite compositions of rational spectral transformations, providing a unified framework for determining the resulting Riccati coefficients.

Furthermore, the proposed method has been systematized in the RIEQ-RST-LH algorithm that was implemented in  {\it Mathematica$^{\circledR}$} for symbolic computations. Its applicability has been illustrated through several examples. These results provide a systematic approach to studying the differential properties of Stieltjes functions under rational spectral transformations.\\


\bibliographystyle{plain}
\bibliography{sn-bibliography-5}

\end{document}